\documentclass[12pt]{article}
\PassOptionsToPackage{colorlinks=true,linkcolor=blue,citecolor=blue,urlcolor=blue}{hyperref}
\usepackage{bbm,authblk,secdot}
\usepackage[margin=3cm]{geometry}
\usepackage{graphicx}
\usepackage{mathrsfs}
\usepackage{stmaryrd}
\usepackage{color}
\usepackage{soul}
\usepackage[dvipsnames]{xcolor}
\usepackage{amsfonts}
\usepackage{amsmath,amssymb,amsthm}
 \usepackage{thmtools}
\usepackage[T1]{fontenc}
\usepackage{mathtools}
\usepackage{aliascnt}
\usepackage[shortlabels] {enumitem}

\usepackage{hyperref}
\usepackage[nameinlink,capitalize]{cleveref}

\usepackage[spacing=true,kerning=true,tracking=true,letterspace=50]{microtype}
\microtypecontext{spacing=nonfrench}
\usepackage{orcidlink}
\usepackage[normalem]{ulem}
\usepackage[]{todonotes}

\hypersetup{pdftitle={Weak solution}, pdfauthor={Oleg, Chengcheng, and Giacomo}}
\numberwithin{equation}{section}

\newtheorem{theorem}{Theorem}[section]
\newtheorem{lemma}[theorem]{Lemma}
\newtheorem{proposition}[theorem]{Proposition}
\newtheorem{corollary}[theorem]{Corollary}
\theoremstyle{remark}

\newtheorem{example}[theorem]{Example}
\newtheorem{remark}[theorem]{Remark}
\newtheorem{definition}[theorem]{Definition}

\crefname{eqn}{Equation}{Equations}
\crefname{assumption}{Assumption}{Assumptions}
\crefname{innercustomthm}{Condition}{Conditions}
\crefrangelabelformat{innercustomthm}{#3#1#4-#5#2#6}

\def\bb2{{\boldsymbol{2}}}

\def\={&\!\!=\!\!&}

\def\<{{\langle}}
\def\>{{\rangle}}
\def\({{\Big(}}
\def\){{\Big)}}

\def\bx{{\mathbf{x}}}

\def\W{{\mathcal W}}

\def\min{{\mathord{{\rm min}}}}

\def\={&\!\!=\!\!&}
\def\bt{\begin{theorem}}
\def\et{\end{theorem}}
\def\bl{\begin{lemma}}
\def\el{\end{lemma}}
\def\br{\begin{remark}}
\def\er{\end{remark}}
\def\bd{\begin{definition}}
\def\ed{\end{definition}}
\def\bp{\begin{proposition}}
\def\ep{\end{proposition}}
\def\bc{\begin{corollary}}
\def\ec{\end{corollary}}
\def\bx{\begin{example}}
\def\ex{\end{example}}
\def\cA{{\mathcal A}}
\def\cB{{\mathcal B}}
\def\cC{{\mathcal C}}

\def\d{{\mathrm{d}}}

\def\cF{{\mathcal F}}

\def\cP{{\mathcal P}}

\def\cT{{\mathcal T}}

\def\mE{{\mathbb E}}
\def\E{\mE}

\def\mN{{\mathbb N}}

\def\mP{{\mathbb P}}
\def\mQ{{\mathbb Q}}
\def\mR{{\mathbb R}}

\def\mW{{\mathbb W}}

\def\geq{\geqslant}
\def\leq{\leqslant}

\def\wt{\widetilde}

\def\L{{\text{Law}}}

\newcommand{\B}{\mathscr B}
\newcommand{\C}{\mathcal C}
\newcommand{\F}{\mathcal F}
\newcommand{\N}{\mathbb N}
\renewcommand{\P}{\mathbb P}
\newcommand{\PP}{\mathcal{P}}
\newcommand{\Q}{\mathbb Q}
\newcommand{\R}{\mathbb R}
\renewcommand{\W}{\mathbb W}

\DeclareMathOperator{\law}{Law}%
\DeclareMathOperator{\Leb}{Leb}%

\def\eps{\varepsilon}
\def\phi{\varphi}

\newcommand{\nn}{\nonumber}

\newcommand{\1}{{\mathbbm 1}}

\newcommand{\norm}[1]{{\left\vert\kern-0.25ex\left\vert\kern-0.25ex\left\vert #1 
    \right\vert\kern-0.25ex\right\vert\kern-0.25ex\right\vert}}
\DeclareMathOperator*{\esssup}{ess\,sup}
\renewcommand{\le}{\leq}
\renewcommand{\ge}{\geq}
\allowdisplaybreaks

\makeatletter
\renewcommand*{\@fnsymbol}[1]{\ensuremath{\ifcase#1\or *\or  \ddagger\or
   \mathsection\or \mathparagraph\or \|\or **\or \dagger\dagger
   \or \ddagger\ddagger \else\@ctrerr\fi}}
\makeatother

\title{Weak approximation rates for SDEs driven by fractional Brownian motion with bounded drift}

\author[1,3,$*$]{Oleg Butkovsky}
\author[2,$**$]{Chengcheng Ling}
\author[2,$**${}$*$]{Giacomo Lucertini}

\affil[1]{\small {Weierstrass Institute

Mohrenstrasse 39, 10117, Berlin, Germany \bigskip}}
\affil[2]{\small {University of Augsburg

Institut f\"ur Mathematik

86159 Augsburg, Germany \bigskip}}
\affil[3]{\small{Humboldt-Universit\"at zu Berlin

Institut für Mathematik

Rudower Chaussee 25, 12489, Germany\bigskip}}

\date{\today}

\begin{document}
\maketitle

\renewcommand{\thefootnote}{*}
\footnotetext[1]{Email: \texttt{oleg.butkovsky@wias-berlin.de}}

\renewcommand{\thefootnote}{**}
\footnotetext[2]{Email: \texttt{chengcheng.ling@uni-a.de}}

\renewcommand{\thefootnote}{***}
\footnotetext[3]{Email: \texttt{giacomo.lucertini@uni-a.de}}

% \author[1,3,$*$]{Oleg Butkovsky}
% \author[2,$**$]{Chengcheng Ling}
% \author[2,$***$]{Giacomo Lucertini}
% \affil[1]{\small Weierstrass Institute, Mohrenstrasse 39, 10117, Berlin, Germany}
% \affil[2]{\small University of Augsburg, Institut f\"ur Mathematik, 86159 Augsburg, Germany}
% \affil[3]{\small Humboldt-Universit\"at zu Berlin, Institut für Mathematik, Rudower Chaussee 25, 12489, Germany}
% \affil[*]{\small Email: \texttt{oleg.butkovsky@wias-berlin.de}}
% \affil[**]{\small Email: \texttt{chengcheng.ling@uni-a.de}}
% \affil[***]{\small Email: \texttt{giacomo.lucertini@uni-a.de}}
% \date{\today}
% \begin{document}
% \maketitle

\begin{abstract}
We consider a multidimensional stochastic differential equation (SDE)
$$ 
\d X_t=b(X_t)\d t+\d B_t^H,
$$
where $B^H$ is a fractional Brownian motion  with the Hurst parameter $H>1/2$, and $b$ is a bounded measurable function. In the range
$H\in(\frac{1}{2},\frac{\sqrt{5}+1}{4})$,
we show that this equation has a unique weak solution and  obtain weak rates of convergence of the corresponding Euler-Maruyama scheme. To the best of our knowledge, this is the first work in which weak rates of convergence are obtained for SDEs driven by fractional Brownian motion with irregular drift beyond the Girsanov regime.
To obtain these results, we further develop the generalized coupling method of Kulik, Scheutzow (2020), Butkovsky, Mytnik (2024) and combine it with the ideas of Hamaguchi, Taguchi (2024).

%\noindent {{\sc Mathematics Subject Classification (2020):}
%		Primary 60L90; %Applications of rough analysis%
 % 60H10; %Stochastic ordinary differential equations
		%60H10; %SDE
 %       60H50, %regularization by noise
	%	Secondary
	%	60H35. %Computational methods for stochastic equations
 % 65C30, %Numerical solutions to stochastic differential and integral equations For theoretical aspects,
		% 60F25 %L^p limit theorems
       % 35K65, %Degenerate parabolic equations
     %   35R05, %PDEs with low regular coefficients and/or low regular data
	%	35B65. %Smoothness and regularity of solutions to PDEs
%		}

%		\noindent{{\sc Keywords:}  Regularization by noise; stochastic sewing; fractional Brownian motion; weak solution, weak Euler-Maruyama}
\end{abstract}
	  
\section{Introduction}
    We consider the following equation 
    \begin{align}\label{eq:SDE}
\d X_t=b(X_t)\d t+\d B_t^H,\quad X_0=x_0\in\mR^d,
\end{align}
where $b:\mR^d\to\mR^d$ is a measurable and $B^H$ is a $d$-dimensional fractional Brownian motion in a filtered probability space $(\Omega,\cF,\mP, (\cF_t))$ with Hurst index $H\in(\frac{1}{2},1)$, which can be defined via the
Mandelbrot - van Ness representation \cite{MVN}:
\begin{align}\label{def:fBM-Hsmall1}
    B_t^H:=\int_{-\infty}^0(|t-s|^{H-\frac{1}{2}}-|s|^{H-\frac{1}{2}})\mathrm{d} W_s+\int_0^t|t-s|^{H-\frac{1}{2}}\mathrm{d} W_s
\end{align}
where $W$ is a two-sided $d$-dimensional standard Brownian motion on some probability
space $(\Omega,\cF,\mP)$. 

It is known that when $H=\frac{1}{2}$, there exists a unique {\it strong} solution to \eqref{eq:SDE} when $b$ is bounded and only measurable \cite{Zvo,Ver}. Later on this type of results were generalized to the cases where $b$ is unbounded but satisfies the so-called Krylov-R\"ockner condition \cite{KR, Zhang}; \cite{FIR, ZZ,  HZ, GP} even push further the results towards the case of distributional $b$, of course with paying a price-only: {\it weak} existence and uniqueness hold.
It turns out that the expected regime for weak well-posedness to \eqref{eq:SDE} 
is \begin{align}
    \label{con:BM}
b\in C^\alpha, \quad \alpha>-\frac{1}{2}.
\end{align} 
Somehow we can clearly see that all of the aforementioned results share a common feature: \eqref{eq:SDE} is a Markovin system for $H=\frac{1}{2}$ therefore  its well-posedness, especially uniqueness, is shown via studying its corresponding Kolmogorov equation, that is the so-called {\it PDE method}, which definitely fails for $H\neq \frac{1}{2}$. 

Given the development of rough path theory \cite{Terry, Gu},  the  well-posedness for \eqref{eq:SDE} with $H\neq \frac{1}{2}$ naturally attracts people's interests. We can find the relevant results for Lipschitz type $b$ from one of the standard books on rough paths-\cite{FH}, of course on  pathwise {\it strong} solution theory. 
Since \cite{CG,GaGu}, the {\it strong} well-posedness for \eqref{eq:SDE} with $H\neq \frac{1}{2}$ and singular $b$ (i.e. non-Lipschitz $b$) becomes one of the central topics in the field of modern stochastic analysis and gets explosive development;  \cite{CG,GaGu} first show the existence and  uniqueness of the strong solution for H\"older continuous $b$
where \begin{align}
    \label{con:fBM}b\in C^\alpha, \quad \alpha>1-\frac{1}{2H},\quad H\in(0,1)
\end{align}
and  \cite{GaGe, Le} manege to extend it to unbounded and discontinuous $b$; recently \cite{DG,DGLL, CD} also obtain the analogous results under \eqref{con:fBM} for multiplicative fractional noise. Due to the nature of rough path theory, that is, a pathwise framework, it seems that the {\it strong} solution theory is more approachable than its weak one under expected weaker assumptions on $b$, for which the only work we are aware of are \cite{BH, GaGe, ART, BG}, however only for weak existence. 

Very recently,  by applying {\it{stochastic sewing}} and {\it{coupling method}}, \cite{BM}, as the first work, obtains the weak well-posedness of \eqref{eq:SDE}, in particular the uniqueness in law, under the condition 
\begin{align}
    \label{con:fBM-w}b\in C^\alpha, \quad \alpha>\frac{1}{2}-\frac{1}{2H},\quad H\in\Big(0,\frac{1}{2}\Big)
\end{align}
which is the analogous condition comparing with \eqref{con:BM} for $H\neq\frac{1}{2}$. The idea therein is to show that any proper approximations $(b_n,X^n)_n$ in the end converges to the unique limit $(b,X)$, where $X$ satisfies \eqref{eq:SDE} in the weak solution sense; it is
additionally introduced an auxiliary {\it coupling process} $\hat X^n$ which satisfies 
\begin{align}\label{eq:SDE-lambd}
    \d\hat X^n=b_n(\hat X^n)\d t+\lambda(X_t-\hat X^n_t)\d t+\d B_t^H,\quad \lambda>1;
\end{align}
such process builds the bridge to estimate the distance between the laws of $X$ and $X^n$: on one hand $X^n$ and $\hat X^n$ have the same law after applying {\it Girsanov Theorem} (i.e. $\lambda(X-\hat X^n)$ is absorbed in the R-N derivative), on the other hand the distance between $X$ and $\hat X^n$ can be quantitatively calculated thanks to {\it stochastic sewing lemma}; in the end, via tuning the {\it coupling constant $\lambda$} in a clever way, yields that the distance of $X$ and $X^n$ converges to $0$ as $n\rightarrow\infty.$\\

In this paper we  study the {\it weak well-posedness} of \eqref{eq:SDE} where 
\begin{align}
    \label{con:main} b \text{ is bounded and measurable}, \quad H>\frac{1}{2}.
\end{align}
We may observe that this case sits exactly the boarder line between \eqref{con:fBM} and \eqref{con:fBM-w}: \eqref{con:main} is stronger than \eqref{con:fBM-w} but weaker than \eqref{con:fBM}. In addition, we also show the numerical approximation for \eqref{eq:SDE} via Euler-Maruyama (EM) scheme 
\begin{align}
    \label{eq:SDE-EM}\d X_t^n=b(X_{k_n(t)}^n)\d t+\d B_t^H,\quad X_0=x_0\in\mR^d, \quad k_n(t):=\frac{\lfloor nt\rfloor}{n}, t\in[0,1]
\end{align}
with  rate $n^{-\frac{2H+1-4H^2}{4}}$ with respect to Wasserstein distance (defined below), which seems to be the first quantitative result on the weak rate of EM approximation for  \eqref{eq:SDE} with singular drift $b$.  

For the existence, actually \cite{GaGe} has showed it under \eqref{con:fBM-w}, which implies the existence under \eqref{con:main}; showing the {\it weak uniqueness, and further the quantitative estimates for scheme \eqref{eq:SDE-EM}}, are the main challenges.   The crucial difficulty lies in two folds: firstly, for controlling the distance between $X^n$ and $\hat X^n$, the application of Girsanov Theorem causes non-trivial regularity requirement for the auxiliary process  $X-\hat X^n$, which yields the requirement on very
fine tuning the parameters appearing from the estimates obtained from stochastic sewing and this somehow in the end limits the regime of $H<\frac{\sqrt{5}+1}{4}$; secondly the important task is to find a smart way to balance all of the error terms so that in the end we get the desired error estimates, especially for the numerical result, we have to guarantee that our result fits the known rate in the special cases, such as $H=\frac{1}{2}$; here if we take $H\rightarrow\frac{1}{2}$, our obtained rate is approaching $n^{-\frac{1}{4}}$, which is $1/2$ times the rate obtained from \cite{OJ,JM,HLL}  and the rate gets to $0$ as $H\rightarrow \frac{\sqrt{5}+1}{4}$. The main reason for this loss is caused by the application of Girsanov theorem. 

Nevertheless, in this work we are able to study the weak solution of \eqref{eq:SDE} with bounded measurable drift in a numerically quantitative way for $H<\frac{\sqrt{5}+1}{4}$. It would be also interesting to explore the regime beyond this scope. We leave it for future work.

\textbf{Convention on constants}. Throughout the paper $N$ denotes a positive constant
whose value may change from line to line; its dependence is always specified in the corresponding statement. For brevity, we will not explicitly state the dependencies of the constants on the parameters $H$ and  $d$, which are considered to be fixed.

\textbf{Acknowledgements}. OB acknowledges funding by the Deutsche
Forschungsgemeinschaft (DFG, German Research Foundation) - CRC TRR SFB 388
“Rough Analysis, Stochastic Dynamics and Related Fields” - Project ID 516748464, subprojects A02 and B08. 
CL and  GL are supported by Deutsche Forschungsgemeinschaft (DFG) - Projektnummer
563883019. This paper is based upon work supported by the National Science Foundation under Grant No. DMS-2424139, while OB was in residence  at the Simons Laufer Mathematical Sciences Institute in Berkeley, California, during the Fall 2025 semester.

\textbf{Declaration of AI}.  All contributions are from authors. No AI tool is essentially used.

\subsection*{Outline of the paper}

We introduce all of the notations that we used in this paper and main results in \cref{sec:main-thm}. \cref{sec:auxi} collects the tools and lemmas that we heavily used in the later proofs. We show the main results in \cref{sec:ab}.

%As it has been addressed in \cite{GG}, the fractional integral \eqref{def:fBM-Hsmall1} actually can be naturally extended to the regime that Hurst parameter $H>1$, that is, for $H\in (1,\infty)\backslash\mZ$, 
%\begin{align}
 %  \label{def:fbmHbig1} 
  % B_t^H:=\int_{0\leq s_1\leq\ldots\leq s_{\lfloor H\rfloor}\leq t}B^{H-\lfloor H\rfloor}_{s_1}\mathrm{d} {s_1}\ldots \mathrm{d}  s_{\lfloor H\rfloor}.
%\end{align}

\section{Preliminaries and Main results}\label{sec:main-thm}
Before we state the main results precisely, let us  introduce the notation that will be frequently used in the paper.
 \subsection{Notation}\label{sec:notations}
Let $(E,d)$ be a metric space, and let $\mathscr{B}(E)$ denote its Borel $\sigma$-algebra. We write $\PP(E)$ for the space of all probability measures on $(E,\mathscr{B}(E))$. Given two probability measures $\mu,\nu\in\PP(E)$, the  Wasserstein (Kantorovich) distance between them is defined by
\begin{equation}\label{wrho}
\W_d(\mu,\nu):=\inf_{\lambda\in\mathscr{C}(\mu,\nu)}\int_{E\times E} d(x,y)\,\lambda(dx,dy),
\end{equation}
where $\mathscr{C}(\mu,\nu)$ denotes the set of all couplings of $\mu$ and $\nu$, that is, all probability measures on $(E\times E,\mathscr{B}(E\times E))$ with marginals $\mu$ and $\nu$, correspondingly. The choice $d(x,y)=\1(x\neq y)$, $x,y\in E$, yields the total variation distance
$$
d_{TV}(\mu,\nu):=\inf_{\lambda\in\mathscr{C}(\mu,\nu)}\int_{E\times E} \1(x\neq y)\,\lambda(dx,dy)=\sup_{A\in\mathscr{B}(E)}|\mu(A)-\nu(A)|.
$$
It is well known that if  $(E,d)$ is Polish and $d$ is bounded, then weak convergence of measures is equivalent to convergence in $W_d$, see, e.g., \cite[Corollary~6.13]{Villani}.

For $\mu,\nu\in\PP(E)$, the Kullback–Leibler divergence (also called relative entropy) between $\mu$ and $\nu$ is given by 
\begin{equation*}
D_{KL}(\mu\|\nu):=\int_E \log \bigl({\frac{d\mu}{d\nu}}\bigr)d \mu,
\end{equation*}
if $\mu\ll\nu$ and $+\infty$ otherwise.

 For probability measures $\mu,\nu$ defined on metric space $(S,\rho):=(C(0,1),\|\cdot\|_\infty\wedge 1)$, we define its Wasserstein distance $\mW$
\begin{align}
    \label{def:W}
    \mW(\mu,\nu):=\inf_{\L(Y)=\mu,\L(Z)=\nu}\mE\Big((\sup_{t\in[0,1]}|Y_t-Z_t|)\wedge1\Big),
\end{align}
and its total variation distance $ d_{TV}$
\begin{align}
    \label{def:TV}
    d_{TV} (\mu,\nu):=\sup_{A\in\cB(S)}|\mu(A)-\nu(A)|.
\end{align}
It is clear that if $\mu=\L(Y)$ and $\nu=\L(Z)$ where $Y$ and $Z$ live in the common probability space then
\begin{align}\label{est:W-TV}
   \mW(\mu,\nu)\leq   d_{TV} (\mu,\nu).
\end{align}
Moreover from Pinsker’s inequality (see e.g. \cite[Proposition 4.8]{Oleg-lecture}
we have 
\begin{align}
    \label{ieq:KL-dv}
     d_{TV} (\mu,\nu)\leq \sqrt{\frac{1}{2}D_{KL}(\mu\|\nu)}.
\end{align}

 For $k\in\mathbb{N}$, $f:\mathbb{R}^d\to \mathbb{R}$, denote $\partial_k f(x):=\frac{\partial f(x)}{\partial x_k}$ for $x\in\mathbb{R}^d$ and   $\nabla f(x):=(\partial_if(x))_{1\leq i\leq d}$, the derivative is understood in the weak sense.
For vector-valued $f$ we use the same notation, and
$\nabla^k f$ is defined via $\nabla(\nabla ^{k-1}f)$ iteratively. For a multi-index $k=(k_1,\ldots,k_d)\in\mN^d$, denote $\partial^k f(x):=\frac{\partial^{|k|} f(x)}{\partial x_1^{k_1} \cdots\partial x_d^{k_d}}$. If $k=(0,\ldots,0)$, we use convention $\partial^kf=f$.

% We denote by ${\cC}^\infty_0$ (${\cC}_p^\infty$, resp.) the set of all continuously infinitely differentiable functions that, along with all of their partial derivatives, are compactly supported (of polynomial growth, resp.).

 For $\alpha\in(0,1)$,  we set $\mathcal{C}^\alpha(\mR^d)$ to be the space of continuous functions such that
\begin{align*}
  \Vert f\Vert_{\mathcal{C}^\alpha}:=[f]_{\mathcal{C}^\alpha}+\sup_{x\in\mR^d}|f(x)|\coloneqq\sup_{x,y\in\mR^d,x\neq y}\frac{|f(x)-f(y)|}{|x-y|^\alpha}+\sup_{x\in\mR^d}|f(x)|<\infty.
\end{align*}
    Here, and often below, we write $\mathcal{C}^\alpha$ instead of $\mathcal{C}^\alpha(\mR^d)$ for simplicity.
    For $\alpha\in(0,\infty)$, we define $\mathcal{C}^\alpha(\mR^d)$ as the space of all functions $f$ defined on $\mR^d$ having bounded derivatives $\partial^k f$ for multi-indices $k\in\mN^d$ with $|k|\leq \alpha$ so that
        \begin{align*}
            \Vert f\Vert_{\mathcal{C}^\alpha}&\coloneqq\|f\|_{\mathcal{C}^{ \lfloor\alpha\rfloor}}+[f]_{\mathcal{C}^\alpha}\coloneqq\sum_{|k|\leq \lfloor\alpha\rfloor}\sup_{x\in\mR^d}|\partial^kf(x)|+\sum_{|k|=\lfloor\alpha\rfloor} [\partial^kf]_{\mathcal{C}^{\{\alpha\}}}<\infty,
        \end{align*}
    where $\{\alpha\}:=\alpha-\lfloor\alpha\rfloor$. Note that the $\mathcal{C}^\alpha$-norm always includes the supremum of the function.
 We also denote the space of bounded measurable functions $\mathcal{C}^0(\mR^d)$  with the supremum norm.
    Note that the functions in $\mathcal{C}^0$ do not need to be continuous.

Let $ L^p(\R^d; \R^m)$ with $p \in [1, \infty] $ denote the standard Lebesgue space.  For convenience we write simply $L^p$ when it does not cause any confusion.
Given Banach space $E$. $L^q([0, 1]; E)$ denotes the Bochner measurable function with finite norm $\Vert f\Vert_{L^q([0, 1]; E)}^q= \int_0^1 \Vert f(t)\Vert_{ E}^q
 \d t,$
for any $q \in [1, \infty]$ (up to the standard essential supremum convention for $q=\infty$).
For $\beta\in(0,1)$ and $p\in[1,\infty)$,  the fractional Sobolev
space $ W^{\beta,p}= W^{\beta,p}(0, 1; E)$ of path $f:[0,1]\rightarrow E$ is defined as the set of $f \in L_p(0, 1; E)$ such that
$$\|f \|_{W^{\beta,p}}:=\|f \|_{L_p} + [f]_{W^{\beta,p}},\quad [f]_{W^{\beta,p}}:= \Big(\int_{[0,1]^2}\frac{\|f_t-f_s\|_E^p}{|t-s|^{\beta p+1}} \d s\d t\Big)^\frac{1}{p}
.$$
%\todo{add notation on $L^m([a,b])$ and $W^k...$}

 In the following we denote the conditional expectation w.r.t. the $\sigma$-algebras of the filtration $(\mathcal{F}_t)_{t\geq0}$ as $\mE_t(\cdot)\coloneqq\mE(\cdot|\mathcal{F}_t), t\geq0$. For $m\in(0,\infty)$, we write $\|X\|_{L^m(\Omega)}:=(\mE|X|^p)^\frac{1}{p}$ and $\|X\|_{L^m_\Omega|\cF_s}:=(\mE[|X|^p|\cF_s])^\frac{1}{p}$. When $m=\infty,$ $\|X\|_{L^\infty(\Omega)}:=\esssup_{\omega\in\Omega}|X(\omega)|.$

 We let $p_t(x)$ denote the known heat density $\frac{1}{(2\pi t)^{d/2}}e^{-\frac{|x|^2}{2t}}$ on $\mR^d$ and we define $$\cP_{t}f(x):=(p_{t}\ast f)(x),x\in\mR^d.$$ 

We use the notation 
    \begin{equation*}
        c(s,t):=(2H)^{-\frac12}|t-s|^H
    \end{equation*}
    to denote the covariance of the fractional Brownian motion at time $t$ and $s$.
    % Then for any $\mathcal F_s$-measurable $\mR^d$ valued random vector $\xi$, we have
    %     \begin{equation}\label{eq:EBt}
    %         \mE_sf(B_t^H+\xi)=\cP_{c^2(s,t)}f(\mE_sB_t^H+\xi).
    %     \end{equation}

 Finally, we fix the notations: for any $0\leq S\leq T,$
\begin{align*}
 [S,T]_\leq^2:=&\{(s,t)\in[S,T]^2|S\leq s  \leq t \leq T\} ,  \\
 [S,T]_\leq^3:=&\{(s,u,t)\in[S,T]^3|S\leq s \leq u \leq t \leq T\} .
\end{align*}
\subsection{Main results}

Our main results are following.

\begin{theorem}[Weak uniqueness]
    \label{thm:main}
    Assume \eqref{con:main} holds. Let $H<\frac{\sqrt{5}+1}{4}$. There exists a unique weak solution to \eqref{eq:SDE}.
\end{theorem}

As a direct application of \cref{thm:main} and Cherny's theorem \cite[Theorem 3.1, Theorem 3.2]{Cherny} together with \cite[Theorem ]{BG} we get the following strong uniqueness result for $d=1$.
\begin{proposition}
    [Strong uniqueness: $d=1$] Let $d=1$.  Assume \eqref{con:main} holds. Let $H<\frac{\sqrt{5}+1}{4}$. There exists a unique strong solution to \eqref{eq:SDE}.
\end{proposition}

\begin{theorem}[Weak approximation rate]
    \label{thm:main-EM}
    Assume \eqref{con:main} holds. Let $H<\frac{\sqrt{5}+1}{4}$. Let $X$, $X^n$ be the solutions to \eqref{eq:SDE} and \eqref{eq:SDE-EM} accordingly. For any $\epsilon>0$,  we have 
    \begin{align}
        \label{est:rate}
    \mW(\L(X^n),\L(X))\leq      C n^{-\frac{2H+1-4H^2}{4}}%{-(\frac12-H+\frac{1}{4H})+\eps}
    \end{align}
    where $C$ depends on $H,\epsilon,d,\|b\|_\infty$.
\end{theorem}

\iffalse 
leave for revision

\subsection{Idea of the analysis}\label{s:idea}
In the following we mainly outline the idea of obtaining the weak convergence rate, since it also hints the weak uniqueness. 
For showing this, we mainly follow the methods of 
{\it{stochastic sewing} \cite{Le}} and {\it{coupling}} (\cite[Chapter 1,2,4]{Oleg-lecture} and \cite{BM}).

Suppose $X$ is a weak solution to \eqref{eq:SDE} and $X^n$ is from \eqref{eq:SDE-EM}, we aim to show 
\begin{align}
    \label{main-goal}
   \lim_{n\rightarrow\infty} \mW(\L(X^n),\L(X))\lesssim n^{-rate},
\end{align}
For this we employ the coupling method: denote 
 $\hat X^n$  the solution to 
\begin{align}
    \label{eq:SDE-nt1}\d \hat X_t^n=b(\hat  X_{k_n(t)}^n)\d t+\lambda(X_t-\hat  X_t^n)\d t+\d B_t^H,\quad X_0=x_0\in\mR^d,
\end{align}
for some $\lambda>0$ which will be fine chosen later. 
Following from \cite{Oleg-lecture, BM}, we know that 
\begin{align}
    \label{ieq:main}
    \mW(\L(X^n),\L(X))\leq &d_{TV}(\L(X^n),\L(\hat X^n))+\mE\|\hat X^n-X\|_{C([0,1])}
  =:I_1+I_2.
\end{align}
For $I_1$ we apply \cref{l:dtv} and \cref{p:fbm}. We can see that  (see \cref{sec:ab})
    \begin{align}
      \label{form:SSL}
        I_2 &\lesssim\mE\sup_{t\in[0,1]}\big|\int_0^te^{-\lambda(t-r)}\big(b(X_r)-b_n(\hat X_{k_n(r)}^n)\big)\d r\big|.%\nonumber\\&\lesssim N\mE\sup_{t\in[0,1]}\big|\int_0^te^{-\lambda(t-r)}\big(b(X_r)-b_n(\hat X_r^n)\big)\d r+.
    \end{align}
    tba...
\fi
    \subsection{Discussion}
    
\begin{enumerate}
    \item Weak well-posedness.

For Markovian systems, weak well-posedness is often more accessible than strong well-posedness. Indeed, weak well-posedness is formulated primarily at the level of probability laws, and in the Markovian setting these laws are naturally connected with the associated Kolmogorov equations. For the corresponding elliptic and parabolic PDEs, a broad range of well-developed analytical tools is available and can be used to establish existence and uniqueness in law.

The situation is substantially different for non-Markovian systems. As already pointed out in the Introduction, compared with the extensive literature on strong well-posedness, there are considerably fewer results concerning weak well-posedness for SDEs driven by fractional noise. One of the main difficulties is precisely the absence of a comparable PDE-based framework in the non-Markovian setting.

Results on weak uniqueness are even more limited. To the best of our knowledge, our result is among the relatively few contributions in this direction following \cite{BM}.

\item Weak approximation.

There are relatively few results on weak convergence rates for Euler-type schemes applied to singular non-Markovian systems. One work that we are aware of and that is particularly close in spirit to the present setting is \cite{Ha-Ta}, where a coupling approach is likewise employed to establish convergence. Nevertheless, there are several substantial differences between the setting and results of \cite{Ha-Ta} and those considered here:

\begin{enumerate}
\item {\it Type of non-Markovianity.}
Although both works deal with non-Markovian equations, the sources of non-Markovianity are different. In our setting, the non-Markovian feature is induced by the fractional noise, whereas in \cite{Ha-Ta} it arises from the particular structure of the coefficients; the driving noise itself remains of Brownian type.

\item {\it Numerical scheme.}
The work \cite{Ha-Ta} mainly considers an interpolated Euler--Maruyama scheme, which is slightly different from the scheme \eqref{eq:SDE-EM} studied here.

\item {\it Notion of convergence.}
The metric employed in \cite{Ha-Ta} measures convergence through terminal-time distributions. In contrast, we study convergence of the laws on the whole time interval, and hence retain information about the full trajectories.

\item {\it Convergence rate.}
Under a setting comparable to ours, and in the absence of additional regularity, the rate obtained from \cite[Theorem 3.1]{Ha-Ta} becomes arbitrarily close to zero. In contrast, in our setting we are still able to obtain an explicit, nontrivial convergence rate.

\end{enumerate}

\end{enumerate}

\section{Auxiliary lemmas}\label{sec:auxi}

In this section, we collect a number of tools and methods which will be needed to prove the main results. 

First, we would need to bound total variation distance between solutions to equation \eqref{eq:SDE-EM} and coupled solutions. This is done using the following general argument. 

\begin{lemma}\label{l:dtv}
	Let $n\in\N$, $x\in\R^d$. Let $f\colon\R^d\to\R^d$ be a measurable function. Let $\xi$, $\wt\xi$ be continuous processes $\Omega\times[0,1]\to\R^d$. Let $Y,\wt Y$ be two processes satisfying $Y_0=\wt Y_0=x$ and 
	\begin{equation*}
		d Y_t=f(Y_{\kappa_n(t)})dt +d\xi_t;\qquad
		d \wt Y_t=f(\wt Y_{\kappa_n(t)})dt +d\wt\xi_t.
	\end{equation*}
	Then
	\begin{equation}\label{xixit}
		d_{TV}(\law(Y),\law(\wt Y))\le 
		d_{TV}(\law(\xi),\law(\wt \xi)).
	\end{equation}
\end{lemma}
\begin{proof}
	Fix $x\in\R^d$, $n\in\N$. Define a map $\Phi\colon\C([0,1];\R^d)\to \C([0,1];\mathbb R^d)$
	inductively as follows. Given a continuous path $\gamma\in\C([0,1];\R^d)$, put
	$\Phi_\gamma(0)=x$, and for $t\in(\frac{k}n,\frac{k+1}n]$, where $k=0,1,\ldots,n-1,$
	define recursively
	\begin{equation*}
		\Phi_\gamma(t):=\Phi_\gamma\Big(\frac{k}n\Big)+\Big(t-\frac{k}n\Big)f\Big(\Phi_\gamma\Big({\frac{k}n}\Big)\Big)
		+\gamma(t)-\gamma\Big(\frac{k}n\Big).
	\end{equation*}
	Then, by definition, we have 
	\begin{equation}\label{yytilde} 
		Y=\Phi_\xi;\quad\wt Y=\Phi_{\wt\xi}.
	\end{equation}
	Next, we note that for any fixed $t\in[0,1]$ the map $\gamma\to\Phi_\gamma(t)$ is $\B(\C([0,1]))/\B(\R^d)$-measurable as a composition of finitely many measurable functions. Therefore, for any $k\in\N$, $t_1,...,t_k\in[0,1]$, $x_1,...,x_k\in\R^d$, the set 
	\begin{equation*}
		\{\gamma\in\C([0,1])\colon \Phi_\gamma(t_1)\le x_1,\Phi_\gamma(t_2)\le x_2,\ldots, \Phi_\gamma(t_k)\le x_k\}
	\end{equation*}
	belongs to $\B(\C([0,1]))$. Since the cylindrical sets generate the Borel $\sigma$-algebra $\B(\C([0,1]))$ (see, e.g., \cite[Chapter 2.2.6]{Shiryaev}), we see that $\Phi$ is  $\B(\C([0,1]))/\B(\C([0,1]))$-measurable. Recalling now \eqref{yytilde}, we conclude
	\begin{equation*}
		d_{TV}(\law(Y),\law(\wt Y))=
		d_{TV}(\law(\Phi_\xi),\law(\Phi_{\wt \xi}))\le 
		d_{TV}(\law(\xi),\law(\wt \xi)).\qedhere
	\end{equation*}	
\end{proof}

We will be applying \cref{l:dtv} with $\xi$ and $\wt \xi$ being a fractional Brownian motion and a  shifted fractional Brownian motion, correspondingly. Next lemma bounds Kullback–Leibler divergence between them. It is an extension of \cite[Theorem~A.2]{BKS20} to the case $H\neq\frac12$.

\begin{lemma}\label{p:fbm}
Let $H\in(0,1)$, $d\in\N$. Let $\phi\colon\Omega\times[0,1]\to \R^d$ be a measurable adapted function with $\phi_0=0$. 
Then for any $\eps>0$ there exists $N=N(\eps)>0$ such that
\begin{equation}\label{fboundpr}
D_{KL}\bigl(\law(B^H_t+\phi_t, t\in[0,1])\big\|\law(B^H_t, t\in[0,1])\bigr)\le  N \E\|\phi\|_{W^{\frac12+H+\eps,2}([0,1])}^2.
\end{equation}	
\end{lemma}	
\begin{proof}
 Fix $\eps>0$.   It is well-known (see, e.g., \cite[Section 5.1.3]{Nu05}) that given a fractional Brownian motion $B^H$ one can construct on the same probability space a standard Brownian motion $W$ such that
\begin{equation*}
B_t^H=\int_0^t K_H(t,s)dW_s,
\end{equation*}	
where $K_H\colon[0,1]^2\to\R_+$ is a certain kernel. 
Define the operator ${K_H\colon L^2([0,1];\R^d)\to\C([0,1];\R^d)}$ by 
\begin{equation*}
(K_Hu)(t):=\int_0^t K_H(t,s)u_s\,ds, \quad t\in[0,1].
\end{equation*}	
It is well-known, that if $g\colon\Omega\times[0,1]\to \R$ is adapted, $g_0=0$, and  $g\in W^{\frac12+H+\eps,2}$ %\todo{introduction of the notation is missing: added}  
a.s. for some $\eps>0$, then $K_H^{-1}g$ is well-defined, adapted (\cite[Proposition 4.4]{DU}), and 
\begin{equation}\label{truecond}
\|K_H^{-1}g\|_{L^2([0,1])}\le N\|g\|_{W^{\frac12+H+\eps,2}([0,1])}
\end{equation}	
for $N=N(\eps)$, see, e.g., \cite[Proposition C.1(iv)]{GaGe}. Even though the proof there is stated for $H<1/2$,  the proof of the proposition contains the  bound 
\begin{equation}\label{ggbound}
\|s^\gamma D^\gamma_{0^+}s^{-\gamma}h\|_{L^2([0,1])}\le N\|h\|_{W^{\gamma+\eps,2}([0,1])},
\end{equation}	
valid for $\gamma\in(0,\frac12)$, $N=N(\gamma,\eps)>0$; here  $D^\gamma_{0^+}$ is the Riemann–Liouville derivative  of order $\gamma$, see \cite{NuaO02}. Comparing this with the explicit formula for $K_H^{-1}$ \cite[formula~11]{NuaO02}, we see that \eqref{ggbound} implies \eqref{truecond} also for the case $H>1/2$. 

Let us define
\begin{equation*}
\wt W_t:=W_t+\int_0^{t} (K_H^{-1}\phi)_r\,dr,\quad t\in[0,1].
\end{equation*}
Then we have 
\begin{equation*}
\int_0^t K_H(t,s)d \wt W_t=B_t^H+(K_H K_H^{-1}\phi)(t)=B_t^H+\phi(t),\quad t\in[0,1].
\end{equation*}
Thus, by  data processing inequality (see, e.g.,  \cite[Equation~3.21)]{Gir}), we get
\begin{align*}
&D_{KL}\bigl(\law(B^H_t+\phi_t, t\in[0,1])\big\|\law(B^H_t, t\in[0,1])\bigr)\\
&\qquad\le 
D_{KL}\bigl(\law(\wt W, t\in[0,1])\big\|\law(W, t\in[0,1])\bigr)\\
&\qquad\le \frac12\E\int_0^1  |(K_H^{-1}\phi)_r|^2\,dr\le N
\E\|\phi\|_{W^{\frac12+H+\eps,2}([0,1])}^2,
\end{align*}
for $N=N(\eps)>0$. Here in the penultimate inequality we used \cite[Theorem~A.2]{BKS20}, and the last inequality follows from \eqref{truecond}. This yields \eqref{fboundpr}.
\end{proof}

Next, we provide a version of taming singularity bound inspired by \cite[Lemma~3.4]{LL}, \cite[Proposition 2.2 and Lemma 2.3]{BFG}.

\begin{lemma}\label{lem:taming}
Let $\lambda>0$, $m\in \N$, $\tau_i>0$, $\Gamma_i\ge0$, $i=1,\ldots,m$, be fixed numbers. Let $(E,d)$ be a complete metric space, and let $g\colon[0,1]\to E$ be a function satisfying 
\begin{equation}
\label{error:con}
d(g(t),g(s))\leq e^{-\lambda s}\sum_{i=1}^m \Gamma_i  |t-s|^{\tau_i},\quad (s,t)\in\Delta_{[0,1]} ,
\end{equation}
Then for any $\alpha\in[0,\min_{i=1,\ldots,m}\tau_i]$,  there exists a constant $N=N(\alpha)>0$ such that for any $(s,t)\in\Delta_{[0,1]}$ we have
\begin{equation}
\label{error:est}
d(g(t),g(s))\leq N \sum_{i=1}^m \Gamma_i |t-s|^{\tau_i-\alpha }\lambda^{-\alpha}.  
\end{equation}
\end{lemma}
\begin{proof}
First of all, we note that for any $\mu>0$, $\tau>0$ we have
\begin{align}\label{intbound}
\sum_{n=0}^\infty e^{-\mu 2^{-n}} 2^{-n \tau}&\le \sum_{n=0}^\infty \int_n^{n+1} e^{-\mu 2^{-x}}2^{-(x-1)\tau}\,dx= N\int_0^\infty e^{-\mu 2^{-x}}2^{-x\tau}\,dx\nn\\
&\le  N\mu^{-\tau}\int_{-\infty}^\infty e^{- 2^{-x}}2^{-x\tau}\,dx\le  N\mu^{-\tau}
\end{align}
for $N=N(\tau)>0$.

Without loss of generality, we assume $\alpha>0$ (otherwise the bound \eqref{error:est} is immediate). Now we follow the idea from \cite[Proof of Lemma 3.4]{LL}. Fix $\alpha\in(0,\min_{i=1,\ldots,m}\tau_i]$,
$(s,t)\in\Delta_{[0,1]}$. Denote $s_n:=s+(t-s)2^{-n}$, $n\in\mN.$ 
Using bounds \eqref{intbound},  \eqref{error:con} and  continuity of $g$,  we derive
\begin{align*}
d(g(t),g(s))&\le \sum_{n=0}^\infty d(g(s_n),g(s_{n+1})) \leq \sum_{n=0}^\infty e^{-\lambda s_{n+1}}\sum_{i=1}^m \Gamma_i|t-s|^{\tau_i}2^{-(n+1)\tau_i}\\
&\le \sum_{i=1}^m \Gamma_i|t-s|^{\tau_i} \sum_{n=0}^\infty  e^{-\lambda (t-s)2^{-n-1}}2^{-n\alpha}
\\
&\le N \sum_{i=1}^m \Gamma_i|t-s|^{\tau_i-\alpha}\lambda^{-\alpha}
\end{align*}
for $N=N(\alpha)>0$, which is 
 \eqref{error:est}.
\end{proof}

To bound the term %\textcolor{blue}{some term from sketch of the proof} 
we would need the following version of the Orlicz-H\"older inequality.

\begin{lemma}\label{lem:Orlicz}
Let $m\ge2$. Then there exists a constant  $C=C(m)>0$ such that for any random variables $X,Y\colon\Omega\to\R^d$ with 
\begin{equation*}
\Gamma:=\E \exp(|X|^{2/m})<\infty    
\end{equation*}
we have 
\begin{equation}\label{orhol}
\E |X| |Y|\le C(1+\log\Gamma)^{\frac{m}2}(1+\E \bigl[|Y|(\log(1+|Y|))^{\frac{m}2}\bigr]).
\end{equation}
\end{lemma}
\begin{proof}
Fix $m\ge2$ and put for $x>0$
\begin{equation*}
\Phi(x):=\int_0^x (e^{s^{2/m}}-1)\,ds;\quad \Psi(x):=
\int_0^x (\log(1+s))^{\frac{m}2}\,ds.
\end{equation*}
We see that $\Phi$, $\Psi$ are convex functions, $\Phi(0)=\Psi(0)=0$, $\Phi'(0)=\Psi'(0)=0$, and $\Phi(x)/x\to\infty$, $\Psi(x)/x\to\infty$ as $x\to\infty$. Furthermore,  $(\Phi')^{-1}=\Psi'$. Therefore,  $\Phi$ and $\Psi$ are complementary $N$-functions in the sense of \cite[Section 1.1]{Raoren}. 

For a random variable $\xi\colon\Omega\to\R^d$, introduce the Orlicz-Luxemburg (gauge) norm, see \cite[Section 1.2]{Raoren}:
\begin{equation*}
\|\xi\|_{\Phi}:=\inf\{\lambda>0: \int_\Omega \Phi(\lambda^{-1}|\xi|)\,d\P\le1\}
\end{equation*}
and define $\|\xi\|_{\Psi}$ similarly. Then, by Orlicz-H\"older inequality \cite[Section~1.2, Theorem~8]{Raoren}
\begin{equation}\label{holderrr}
\E |X| |Y|\le 2\|X\|_{\Phi}\|Y\|_{\Psi}.
\end{equation}

Since the function $s\mapsto e^{s^{2/m}}-1$ is increasing,  we immediately get for any $x>0$
\begin{equation*}
\Phi(x)\le x e^{x^{2/m}}= \frac{x e^{x^{2/m}}}{e^{2x^{2/m}}-1}(e^{2x^{2/m}}-1)\le C_0(e^{2x^{2/m}}-1) 
\end{equation*}
for some $C_0=C_0(m)>0$, where we also used that $m\ge2$. Therefore, for any $\theta\in(0,1]$ we have
\begin{equation*}
\E \Phi(2^{-\frac{m}2}\theta^{\frac{m}2} |X|)\le C_0 (\E e^{\theta|X|^{\frac2m}}-1)\le C_0(\Gamma^\theta-1).
\end{equation*}
We take now $\theta:=\frac{\log(1+C_0^{-1})}{\log \Gamma}\wedge1$. Then $C_0(\Gamma^\theta-1)\le1$, 
which implies 
\begin{equation}\label{xphib}
\|X\|_{\Phi}\le 2^{\frac{m}2}\theta^{-\frac{m}2}\le C(1+\log\Gamma)^{\frac{m}2}.
\end{equation}

Next, by convexity of $\Psi$ and since $\Psi(0)=0$, we get 
\begin{equation*}
\E \Psi\bigl(\frac{|Y|}{1+\E\Psi(|Y|)}\bigr)\le 
\frac{\E\Psi(|Y|)}{1+\E\Psi(|Y|)}\le1
\end{equation*}
Thus,
\begin{equation*}
\|Y\|_{\Psi}\le 1+\E\Psi(|Y|)\le1+\E |Y|(\log(1+|Y|))^{\frac{m}2}.
\end{equation*}
Combining this with \eqref{xphib} and substituting into \eqref{holderrr}, we get \eqref{orhol}.
\end{proof}

\cref{lem:Orlicz} allows us to bound the moments of a random variable if its moments under an equivalent probability measure $\Q$ are known, but only logarithmic moments of the corresponding  Radon-Nykodim derivative are available.  More precisely, the following inequality holds.

\begin{corollary}\label{c:Orlicz}
Let $m\ge2$. Let $\Q$ be a probability measure on $(\Omega,\F)$. Assume that $\P$ is absolutely continuous with respect to $\Q$. Then there exists a constant $C=C(m)>0$ such that for any random variables $X\colon\Omega\to\R^d$ with 
\begin{equation*}
\Gamma:=\E^\Q \exp(|X|^{2})<\infty    
\end{equation*}
we have 
\begin{equation}\label{ormeasure}
\E^\P |X|^m\le 
C(1+\log\Gamma)^{\frac{m}2}(1+\E^{\P} \bigl[(\log(1+\frac{d \P}{d\Q}))^{\frac{m}2}\bigr]).
\end{equation}    
\end{corollary}

\begin{proof}
We apply \cref{lem:Orlicz} with $|X|^m$ in place of $X$ and $Y:=\frac{d \P}{d\Q}$. 
By the change of measure formula, we derive
\begin{align*}
\E^\P |X|^m&=\int_\Omega |X|^m \frac{d \P}{d\Q}d\Q\le C(1+\log\Gamma)^{\frac{m}2}(1+\E^{\Q} \bigl[\frac{d \P}{d\Q}(\log(1+\frac{d \P}{d\Q}))^{\frac{m}2}\bigr])\\
&= C(1+\log\Gamma)^{\frac{m}2}(1+\E^{\P} \bigl[(\log(1+\frac{d \P}{d\Q}))^{\frac{m}2}\bigr]).\qedhere  
\end{align*}
\end{proof}

Finally, a crucial tool for us would be the stochastic sewing lemma of L\^e \cite{Le}. To best suit our purpose herein, we state a conditional version of the lemma originated from
%the works 
\cite[Lemma 2.6]{GG} but without shifting. The proof essentially is the same as the one for \cite[Lemma 2.6]{GG}, therefore we leave the detailed proof for readers.
%and 
%\cite[Lemma 4.1]{DHL}.

\begin{lemma}[Exponential  Stochastic sewing]\label{lemm:sewing-lemm} Let $m,p\geq2$, $(S,T)\in\Delta_{[0,1]}$, $\eps_1,\eps_2>0$,  $\Gamma_1,\Gamma_2\ge0$ are $\cF_s$-measurable random variables.
Let $(A_{s,t})_{(s,t)\in\Delta_{[0,1]}}$ be an $(\mathcal{F}_t)_{t\in[0,1]}$-adapted process with values in $\mR^d$. Suppose that  for all $(s,u,t)\in[S,T]_\leq^3$ the following bounds hold:
\begin{align}
%\esssup_{\omega\in\Omega}
\big\|\mE_s|A_{s,t}|\big\|_{L^\infty_\Omega}
&\leq \Gamma_1|t-s|^{\frac{1}{2}+\eps_1},\label{sewing-con-1}\\
\|\mE_s\delta A_{s,u,t}\|_{L^\infty_\Omega}&\leq \Gamma_2|t-s|^{1+\epsilon_2}.\label{sewing-con-2}
\end{align}
Then there exists a unique (up to modification) $(\mathcal{F}_t)_{t\in[0,1]}$-adapted process $\mathcal{A}:\Omega\times[S,T]\rightarrow L^\infty(\Omega)$ such that $\mathcal{A}_S=0$ and the following bounds hold for some constants $K_1$, $K_2>0$:
\begin{align}
\big\|\mE_s|\mathcal{A}_t-\mathcal{A}_s-A_{s,t}|\big\|_{L^\infty_\Omega}&\leq K_1|t-s|^{\frac{1}{2}+\epsilon_1},\quad (s,t)\in[S,T]_\leq^2,\label{lem:sewing-est-1}\\
\|\mE_s(\mathcal{A}_t-\mathcal{A}_s-A_{s,t})\|_{L^\infty_\Omega}&\leq K_2|t-s|^{1+\epsilon_2},\quad (s,t)\in[S,T]_\leq^2.\label{lem:sewing-est-2}
\end{align}
Moreover, there exist positive constants $\mu$ and $N$  depending only on $\eps_1,\eps_2>0$ and $d$
such that $\mathcal{A}$ satisfies the bound
\begin{equation}
\label{lem:sewing-est-3}
\mE\Big[\exp\Big(\mu\frac{|\cA_t-\cA_s|^2}{(\Gamma_1|t-s|^{\frac{1}{2}+\epsilon_1}+\Gamma_2|t-s|^{1+\epsilon_2})^2}\Big)\Big|\cF_s\Big]\leq N.
\end{equation}
%In particular, if \eqref{sewing-con-2} and \eqref{sewing-con-1} hold with $m=n=\infty$, then there exists positive constant $\kappa$  depending only on $\epsilon_1, \epsilon_2$ such that the bound 
%\begin{align}
 %   \label{sew:exp-bd}
 % \E\exp\Big(\frac{\Bigl|\cA_t-\cA_s\Bigr|^2}{N\Gamma_1|t-s|^{\frac{1}{2}+\epsilon_1}+N\Gamma_2|t-s|^{1+\epsilon_2}}\Big)\leq \kappa
%\end{align}
%holds for all $(s,t)\in[S,T]_\leq^2.$
\end{lemma}

We now recall some well-known estimates for fractional Brownian motion and heat kernel %that are stated and proved in \cite[Propositions 3.6, 3.7]{BDG}
\begin{lemma}[{\cite[Propositions 3.6, 3.7]{BDG}\label{lems:BDG}}]
    Let $B^H$ be a fractional Brownian motion of Hurst parameter $H\in(0,1)$. Moreover, recall the notation for the heat kernel $p_t(x)$ and covariance function $c(s,t)$ (see Section \ref{sec:notations}. Then for any $(s,u,t)\in[0,1]^3_\leq$, $p\geq1$
    \begin{enumerate}
\renewcommand{\labelenumi}{(\roman{enumi})}
        \item  there exists a constant $C_1=C_1(p,d,H)$ such that
        \begin{equation}\label{est:moments-increments}
            \| B^H_t - B^H_s \|_{L^p(\Omega)}\leq N |t-s|^H;
        \end{equation}
        \item $%\label{eq:EBt}
        \mE_sf(B_t^H+\xi)=\cP_{c^2(s,t)}f(\mE_sB_t^H+\xi)$, for any $\mathcal F_s$-measurable $\mR^d$ valued random vector $\xi$;
        %
        % \item if $|t-u|\leq|u-s$, then $|c(s,t)^2-c(s,)^2|\leq N |t-u||t-s|^{2H-1}$, for some $N=N(H)$
        %\item if $|t-u|\leq|u-s|$, then $ \| \mE_s(B^H_t - B^H_u) \|_{L^p(\Omega)}\leq N |t-u||t-s|^{H-1} $ for some constant $N=N(p,d,H)$. ((not used??))}
        \item for any $\mu\in[0,1]$ and any bounded function $f$ there exists a constant $N=N(\mu,d,H)$ so that  one has a.s.
    \begin{align}
        \label{ine:regu-Pt}
        |\mE_s\big(f(B_t^H+\xi)-f(B_t^H+\eta)\big)|\leq N\|f\|_\infty|\xi-\eta|^\mu|t-s|^{-H\mu} \qquad \text{$\mP$-a.s.,}
    \end{align}
    for any $\cF_s$-measurable random variables $\xi,\eta$.
    \end{enumerate}
    Moreover, for any $\alpha,\beta\in[0,1], \alpha\leq\beta$, $f\in  C^\alpha(\R^d)$, there exists a positive constant $N=N(\alpha,\beta,d,H)$ such that
    \begin{enumerate}
    \renewcommand{\labelenumi}{(\roman{enumi})}
\setcounter{enumi}{3}
        \item $\|\cP_{c^2(s,t)}f\|_{C^{\beta}(\R^d)}\leq N (t-s)^{(\alpha-\beta)H}\|f\|_{C^\alpha(\R^d)}$, for some $N=N(\alpha,\beta,d)$
        \item $\|\cP_{c^2(s,t)}f-\cP_{c^2(s,u)}f\|_{C^{\beta}(\R^d)}\leq N \|f\|_{C^\alpha(\R^d)} (u-s)^{(\alpha-\beta)H-1}(t-u)$.
    \end{enumerate}

\end{lemma}

% \begin{lemma}
%     For any $\mu\in[0,1]$ there exists a constant $N=N(\mu)$ so that for any bounded function $f$, for any $(s,t)\in[0,1]_\leq^2$, for any $\cF_s$-measurable function $\xi,\eta$ one has a.s.
%     \begin{align}
%         \label{ine:regu-Pt}
%         |\mE_s\big(f(B_t^H+\xi)-f(B_t^H+\eta)\big)|\leq N\|f\|_\infty|\xi-\eta|^\mu|t-s|^{-H\mu}.
%     \end{align}
% \end{lemma}
% \begin{proof}
%     Argument proceeds along the same lines as \cite[Lemma 3.4]{BM} combining with \cite[Proposition 3.8]{BDG}.
% \end{proof}
\begin{lemma}
   \label{lem:4-points}    For $\alpha \in [0,1],f\in \cC^\alpha, t \in (0,1],$ and $\mu,\nu\in[0,1]$, one has the bounds, with some constant $N=N(H,\alpha,d)$, % depending only on $H, \alpha,  d$, 
   accordingly
      \begin{align}
            \label{eq:heat}
           & |\mathcal{P}_{c(H)t^{2H}} f(x_1)-\mathcal{P}_{c(H)t^{2H}}f(x_2)-\mathcal{P}_{c(H)t^{2H}} f(x_3)+ \mathcal{P}_{c(H)t^{2H}}f(x_4)|
          \notag\\
            &   \le C \|f\|_{\cC^\alpha}\big( t^{ H(\alpha-1-\mu)} |x_1-x_2|^\mu|x_1-x_3|  + t^{ H(\alpha-\nu)} |x_1-x_2-x_3+x_4|^\nu \big)
             \end{align}
             for any $x_1,x_2,x_3,x_4\in\R^d$.
\end{lemma}
\begin{proof}
We claim for $f\in C^2_b$, $x_1,x_2,x_3,x_4\in\R^d$ and $\mu,\nu\in[0,1]$ we have   \begin{equation}\label{eq:four_points_weight}
        |f(x_1)-f(x_2)-f(x_3)+f(x_4)|\leq \|\nabla f\|_{C^{\mu}}|x_2-x_1|^\mu|x_3-x_1| + \|f\|_{C^\nu}|x_1-x_2-x_3+x_4|^\nu.
    \end{equation}
    Indeed,
\begin{align*}
        f(x)-f(x+z)-f(y)+f(y+z) =\int_0^1 z\cdot(\nabla f(x+\theta z)-\nabla f(y+\theta z))d\theta,
    \end{align*}
    hence 
    \begin{align*}
        |f(x)-f(x+z)-f(y)+f(y+z)| \leq |z||x-y|^\mu\|\nabla f\|_{C^\mu}.
    \end{align*}
    Choosing $x=x_1, y=x_3, z =x_2-x_1$, we get
    \begin{align*}
        |f(x_1)-f(x_2)-&f(x_3)+f(x_4)|\\\leq &|f(x_1)-f(x_1+x_2-x_1)-f(x_3)+f(x_3+x_2-x_1)|\\&+|f(x_4)-f(x_3+x_2-x_1)|\\\leq&\|\nabla f\|_{C^{\mu}}|x_2-x_1|^\mu|x_3-x_1| + \|f\|_{C^\nu}|x_1-x_2-x_3+x_4|^\nu.
    \end{align*}

    Applying \eqref{eq:four_points_weight} for $\mathcal{P}_{c(H)t^{2H}}f$ and use standard estimates for the heat kernel yields \eqref{eq:heat}. 
\end{proof}

\section{Proofs of  the main results}\label{sec:ab}

In this section, we prove the main results, namely \cref{thm:main,thm:main-EM}. We first show the auxiliary integral bounds  with general forms in \cref{sec:inte} then apply it into \cref{sec:mainproof}.
\subsection{Integral bounds}
\label{sec:inte}
% \textcolor{blue}{\\Exponential taming of singularities\\all integral bounds we need
% }
With the desired estimates from \cref{sec:mainproof} in mind, we show the following estimates with general forms as preparation. 

Let us first show the regularization lemma which is analog to \cite[Lemma 4.6]{Oleg-lecture}.
\begin{lemma}
   \label{lem:reg_new} 
   Let $m\geq2, \mu_1\in(0,\frac{1}{2H}),\mu_2\in(0,\frac{1-H}{H}),\mu_3\in[0,1],\tau\in(0,1)$. Let $f:\mR^d\to\mR^d$ be a bounded measurable function and $w:[0,1]\to \mR_+$ be a bounded continuous function.  Let $\varphi,\psi:[0,1]\times\Omega\to\mR^d$ be measurable processes adapted to the filtration $(\cF_t)_{t\in[0,1]}$. Assume that
   \begin{equation}\label{cond:mu3}
       \mu_3\tau+(1-\mu_3)> H,
   \end{equation}
   and
   \begin{align}
       \label{con_new}
       [\psi]_{L^m(\Omega,C^1[0,1])},[\varphi]_{L^m(\Omega,C^1[0,1])}<\infty, \qquad \|\varphi-\psi\|_{L^m(\Omega,C^\tau(0,1))}<\infty.
   \end{align}
   Then  there exists a constant $N=N(H,m,d,\mu_1,\mu_2,\mu_3,\tau)>0$ such that for any $(s,t)\in[0,1]_\leq^2$,  we have 
   \begin{align}
        \big\|&\int_s^tw_r\big(f(B_r^H+\varphi_r)-f(B_r^H+\psi_r)\big)\d r\big\|_{L^m(\Omega)}\nonumber\\&\leq  N\|f\|_\infty\|w\|_\infty \big(|t-s|^{1-\mu_1 H}\|\varphi-\psi\|_{L^m(\Omega,C^0([s,t]))}^{\mu_1}\nonumber\\&\qquad+|t-s|^{2 -(\mu_2+1) H}\|\varphi-\psi\|_{L^m(\Omega,C^0([s,t]))}^{\mu_2}[\varphi]_{L^m(\Omega,C^1([s,t]))}\nonumber\\&\qquad+|t-s|^{1+\mu_3\tau + (1-\mu_3)-H}([\varphi]_{L^m(\Omega,C^1([s,t]))}+[\psi]_{L^m(\Omega,C^1([s,t]))})^{1-\mu_3}\|\varphi-\psi\|_{L^m(\Omega,C^\tau([s,t]))}^{\mu_3}\big).\label{lem:reg-2e_new}
   \end{align}
\end{lemma}
\begin{proof}
Fix $(S,T)\in\Delta_{[0,1]}$. 
We distribute the ideas of proof into three steps according to the requirement for the regularity of $f$. 

\textbf{Step 1.} We first consider the case $f\in \C^1(\R^d)$. We would like to  apply stochastic sewing lemma (\cref{lemm:sewing-lemm} with $p=m$) to the following processes    \begin{align*}
A_{s,t}:&=\int_s^tw_r\mE_s\big(f(B_r^H+\varphi_s)-f(B_r^H+\psi_s)\big)\d r,\quad (s,t)\in\Delta_{[S,T]}\\
\cA_{t}:&=\int_0^tw_r\big(f(B_r^H+\varphi_r)-f(B_r^H+\psi_r)\big)\d r,\quad t\in[0,1].
    \end{align*}
    For \eqref{sewing-con-1}, we see from \eqref{ine:regu-Pt} 
    \begin{align*}
        \|A_{s,t}\|_{L^m(\Omega)}&\leq N \|w\|_\infty\|f\|_\infty \int_s^t(r-s)^{-\mu_1 H}\|\varphi-\psi\|_{L^m(\Omega,C^0([s,t]))}^{\mu_1}\d r\\&\leq N\|w\|_\infty\|f\|_\infty|t-s|^{1-H{\mu_1}}\|\varphi-\psi\|_{L^m(\Omega,C^0([s,t]))}^{\mu_1}.
    \end{align*}
    For $\mu_1\in(0,\frac{1}{2H})$ we have $1-H{\mu_1}>\frac{1}{2}$. 
    Concerning \eqref{sewing-con-2}, following the identity for any $\cF_s$-measurable $\xi$
    \begin{align*}
        \mE_sf(B_t^H+\xi)=\mathcal{P}_{c(H)|t-s|^{2H}}f(\mE_sB_t^H+\xi)
    \end{align*}we get for $(s,u,t)\in[0,1]_\leq^3$
    \begin{align*}
        &|\mE_s\delta A_{s,u,t}| \\=& \big|\int_u^tw_r\mE_s\big(\mE_s\big(f(B_r^H+\varphi_s)-f(B_r^H+\psi_s)\big)-\mE_u\big(f(B_r^H+\varphi_u)-f(B_r^H+\psi_u)\big)\big)\d r
       \big| 
        \\=&\big| \int_u^tw_r\mE_s\mE_u\big(f(B_r^H+\varphi_s)-f(B_r^H+\psi_s) -f(B_r^H+\varphi_u)+f(B_r^H+\psi_u)\big)\d r\big|\\\leq& \|w\|_\infty\mE_s\int_u^t\big|\big(\mathcal{P}_{c^2(u,r)}f(\mE_uB_r^H+\varphi_s)-\mathcal{P}_{c^2(u,r)}f(\mE_uB_r^H+\psi_s) \\&\qquad\qquad\qquad-\mathcal{P}_{c^2(u,r)}f(\mE_uB_r^H+\varphi_u)+\mathcal{P}_{c^2(u,r)}f(\mE_uB_r^H+\psi_u)\big)\big|\d r\\\leq& N\|w\|_\infty\|f\|_{\infty}\mE_s\int_u^t
         \big( (r-u)^{-(\mu_2+1) H} |\varphi_s-\psi_s|^{\mu_2}|\varphi_s-\varphi_u|  \\&\qquad\qquad\qquad\qquad+ (r-u)^{-H} |(\varphi_s-\psi_s)-(\varphi_u-\psi_u)| \big)\d r,
    \end{align*}
    where the last inequality follows from \cref{lem:4-points}. For any $\mu_3\in[0,1]$, we have
    \begin{align*}
    	|(\varphi_s-\psi_s)-(\varphi_u-\psi_u)|=&|(\varphi_s-\varphi_u)-(\psi_s-\psi_u)|^{\mu_3}|(\varphi_s-\psi_s)-(\varphi_u-\psi_u)|^{1-\mu_3}\\
		\leq&(u-s)^{\mu_3\tau+(1-\mu_3)}\|\varphi-\psi\|_{C^\tau([s,u])}^{\mu_3}([\varphi]_{C^1}+[\psi]_{C^1})^{1-\mu_3}\\
		\leq&(t-s)^{\mu_3\tau+(1-\mu_3)}\|\varphi-\psi\|_{C^\tau([s,u])}^{\mu_3}([\varphi]_{C^1}+[\psi]_{C^1})^{1-\mu_3}.
    \end{align*}
    Then
    \begin{align*}
        \|\mE_s&\delta A_{s,u,t}\|_{L^m(\Omega)} \\\leq& N\|w\|_\infty\|f\|_{\infty} \Big( (t-s)^{2-(\mu_2+1) H}\|\varphi-\psi\|_{L^m(\Omega,C^0([s,t]))}^{\mu_2}[\varphi]_{L^m(\Omega,C^1[0,1])}\\&\qquad\qquad\qquad+(t-s)^{1+\mu_3\tau+(1-\mu_3)-H}([\varphi]_{L^m(\Omega,C^1([s,t]))}\\&\qquad\qquad\qquad+[\psi]_{L^m(\Omega,C^1([s,t]))})^{1-\mu_3} \|\varphi-\psi\|_{L^m(\Omega,C^\tau([s,t]))}^{\mu_3}\Big),
    \end{align*}
    noticing that $2-(\mu_2+1) H>1$ if and only if $\mu_2<\frac{1-H}{H}$, and that $\mu_3\tau+(1-\mu_3)-H+1>1$.
{Moreover we clearly have that $\mathcal{A}$ is an adapted process, $\mathcal{A}_0=0$ and
    \begin{align*}
     \Vert \mathcal{A}_t-\mathcal{A}_s-A_{s,t}\Vert_{L^m(\Omega)}
     & \leq \|f\|_{\infty}\|w\|_\infty|t-s|,\\
     \Vert \mE_s[\mathcal{A}_t-\mathcal{A}_s-A_{s,t}]\Vert_{L^m(\Omega)}&\leq % \Vert \int_s^tw_r\mE_s\big(f(B_r^H+\varphi_s)-f(B_r^H+\varphi_r)\big)\d r\Vert_{L^m(\Omega)}\\&\quad\quad+ \Vert \int_s^tw_r\mE_s\big(f(B_r^H+\phi_s)-f(B_r^H+\phi_r)\big)\d r\Vert_{L^m(\Omega)}\\&\leq
     \|f\|_{C^1}\|w\|_\infty ([\varphi]_{L^m(\Omega,C^1[s,t]) }+[\psi]_{L^m(\Omega,C^1[s,t])}) |t-s|^{2},
    \end{align*}
    for any $(s,t)\in[0,1]^2_\leq$. 
    Therefore \eqref{lem:sewing-est-3} gives \eqref{lem:reg-2e_new}.}

The rest of the proof follows steps 2-4 of \cite[Lemma 4.6]{BLM}. 
    
    \textbf{Step 2.} We now consider $f$ to be a bounded continuous function.  For $n\in\mathbb{N}$, we set $f_n:=\mathcal{P}_{\frac{1}{n}}b\in C^\infty([0,1])$. Then \eqref{lem:reg-2e_new} holds for $f_n$. Moreover, $f_n\xrightarrow[n\to\infty]{}f$ pointwise and $\|f_n\|_\infty\leq\|f\|_\infty$. Then by Fatou's Lemma, \eqref{lem:reg-2e_new} holds for $f$.

    \textbf{Step 3.} Let now $f$ be a bounded measurable function. By Lusin's theorem, there exists a bounded continuous function $f_\delta : \R^d \to \R$  such that $\Leb(\{f_\delta\neq f\})\leq\frac\delta2$ and $\|f_\delta\|_\infty\leq\|f\|_\infty$. Let $U_\delta$ be an open set of measure $\delta$ containing
the set $\{f_\delta = f\}$; such set exists since the Lebesgue measure is regular. Then
\begin{align*}
    \big\|\int_s^tw_r\big(f(B_r^H+\varphi_r)-&f(B_r^H+\psi_r)\big)\d r\big\|_{L^m(\Omega)}\\\leq&\big\|\int_s^tw_r\big(f_\delta(B_r^H+\varphi_r)-f_\delta(B_r^H+\psi_r)\big)\d r\big\|_{L^m(\Omega)}\nonumber\\&+\big\|\int_s^tw_r(f-f_\delta)(B_r^H+\varphi_r)\d r\big\|_{L^m(\Omega)}\nonumber\\&+\big\|\int_s^tw_r(f-f_\delta)(B_r^H+\psi_r)\d r\big\|_{L^m(\Omega)}\nonumber=I_1+I_2+I_3. 
\end{align*}
Since $f-f_\delta\leq2\|f\|_{\infty}\mathbbm{1}_{U_\delta}$, by \cref{lemm:indicators} for any $\eps\in(0,\frac12)$,
\begin{equation*}
    I_2,I_3\leq 2\|f\|_{\infty}\|w\|_{\infty}\delta^{\frac{d}{\eps}}.
\end{equation*}
On the other hand, we can apply Step 2 to estimate $I_1$. Then
\begin{align*}
   &  \big\|\int_s^tw_r\big(f(B_r^H+\varphi_r)-f(B_r^H+\psi_r)\big)\d r\big\|_{L^m(\Omega)}\\& \leq N \|f\|_\infty\|w\|_\infty \big(|t-s|^{1-\mu_1 H}\|\varphi-\psi\|_{L^m(\Omega,C^0([s,t]))}^{\mu_1}\\&\quad\quad+|t-s|^{2 -(\mu_2+1) H}\|\varphi-\psi\|_{L^m(\Omega,C^0([s,t]))}^{\mu_2}[\varphi]_{L^m(\Omega,C^1([s,t]))}\\&\quad\quad+|t-s|^{1+\mu_3\tau + (1-\mu_3)-H}([\varphi]_{L^m(\Omega,C^1([s,t]))}+[\psi]_{L^m(\Omega,C^1([s,t]))})^{1-\mu_3}\|\varphi-\psi\|_{L^m(\Omega,C^\tau([s,t]))}^{\mu_3}\big)\\&\quad+\|f\|_{\infty}\|w\|_{\infty}(1+[\varphi]_{L^m(\Omega,C^1([s,t]))})\delta^{\frac{d}{\eps}}.
\end{align*}
This holds for any $\delta>0$, then we can pass to the limit $\delta\to0^+$ and get \eqref{lem:reg-2e_new}.
\end{proof}

\begin{remark}\label{rem:about-S11}
 We can see that the above estimates play crucial roles in later proof, especially the way of taking those parameters.   If we compare \eqref{lem:reg-2e_new} with \cite[(4.18)]{Oleg-lecture}, the proofs are rather similar as both are obtained applying the stochastic sewing lemma \cite[Theorem 2.4]{Le}. The critical difference is that we bound the term $\|\mE_s\delta A_{s,u,t}\|_{L^m(\Omega)}$ exploiting the 4-points approximation of \cref{lem:4-points}. Using a 2-points approximation as in the proof of \cite[Lemma 4.6]{Oleg-lecture} would lead to the estimate
   \begin{align}
        \label{lem:reg-2_old}
        \big\|&\int_s^tw_r\big(f(B_r^H+\varphi_r)-f(B_r^H+\psi_r)\big)\d r\big\|_{L^m(\Omega)}\nonumber\\&\leq  N\|f\|_\infty\|w\|_\infty \big(|t-s|^{1-H\mu_1}\|\varphi-\psi\|_{L^m(\Omega,C^0[s,t])}^{\mu_1}\nonumber\\&\qquad+|t-s|^{1+\mu_2(1-H)}([\varphi]_{L^m(\Omega,C^1[s,t]) }+[\psi]_{L^m(\Omega,C^1[s,t])})^{\mu_2}\big),
   \end{align}
   for any $\mu_2\in(0,1)$. Notice that, when $\mu_3=1$, the estimate \eqref{lem:reg-2e_new} is given only in term of $\|X-\hat X^n\|_{L^m(\Omega,C^0([s,t]))}$ or $\|X-\hat X^n\|_{L^m(\Omega,C^{\tau}([s,t]))}$.
   %We now 
  For this point we can see clearer in  \cref{rem:H34}. Therein we explain why \eqref{lem:reg-2_old}, combined to the coupling technique, only allows to get the uniqueness for the SDE (and consequently the convergence for the Euler-Maruyama scheme) for $H<\frac34$, not for $H<\frac{\sqrt{5}+1}{4}$ which is lager than $\frac{3}{4}$. 
\end{remark}

\subsubsection{(Discretization of the perturbation)}

\begin{lemma}\label{lem:S21}
       Let $m\geq2, \mu_1\in(0,\frac{1}{2H}),\mu_2\in(0,\frac{1-H}{H})$. Let $f\in C^1(\R^d)$  %$f:\mR^d\to\mR^d$ be a $C^1$ function %bounded measurable function 
       and $w:[0,1]\to \mR_+$ be a bounded continuous function.  Let $h^n:[0,1]\times\Omega\to\mR^d$ be measurable processes adapted to the filtration $(\cF_t)_{t\in[0,1]}$ and $K>0$ a constant such that, for any $r\in[s,t]$,
    \begin{align}
        |h^n_r-h^n_{k_n(r)}|&\le n^{-1}M \label{eq:disc_psi}, \\
        | h^n_t -\mE_s h_t^n | & \le |t-s|M, \label{eq:stoc_psi0}\\
        | h^n_{k_n(t)} -\mE_s h^n_{k_n(t)} | & \le |t-s| M.\label{eq:disch}
    \end{align}
    %{Moreover, let $f\in C^1(\R^d)$.}
   Then  there exists a constant $N=N(m,\mu_1,\mu_2)>0$ such that for any $(s,t)\in[0,1]_\leq^2$,  we have 
    \begin{align}
    \label{est:expSSL-S21}
    \mE\exp\Bigl(\mu\frac{|\int_s^tw_r(f(B_r+h^n_r)-f(B_{r}+h^n_{k_n(r)}))\d r|^2}{\|w\|_\infty^2 \|f\|_\infty^2 M^2\big( n^{-\mu_1H} |t-s|^{1-\mu_1H}+  n^{-\mu_2H}(t-s)^{2-\mu_2H-H} \big)^2}\Bigr)\leq N.
   %  \\
   %  \big\|\int_s^tw_r(f(B_r+h^n_r)-&f(B_{r}+h^n_{k_n(r)}))\d r\big\|_{L^m(\Omega)}
   %  \nonumber\\&\leq N\|w\|_\infty\|f\|_\infty\big(|t-s|^{1-H{\mu_1}} n^{-\mu_1}K^{\mu_1}
   % + n^{-\mu_2 H} |t-s|^{2-(\mu_2+1)H}K\big).   
    \end{align}
\end{lemma}
\begin{proof}
In the following we show \eqref{est:expSSL-S21} via stochastic sewing \cref{lemm:sewing-lemm}. 

   Set
    \begin{align*}
        A_{s,t}:&=\int_s^tw_r\mE_s\big(f(B_r^H+\mE_sh^n_r)-f(B_r^H+\mE_s h^n_{k_n(r)})\big)\d r,\\
        \cA_{t}:&=\int_0^tw_r\big(f(B_r^H+ h^n_r)-f(B_r^H+ h^n_{k_n(r)})\big)\d r.
    \end{align*}
    From \eqref{ine:regu-Pt} and \eqref{eq:disc_psi} we have%\todo{to be revise}
    \begin{align}\label{est:A-S21}
        |A_{s,t}|&\leq \|w\|_\infty\|f\|_\infty \int_s^t(r-s)^{-\mu_1 H}(\mE_s| h^n_r- h^n_{k_n(r)}|)^{\mu_1}\d r\nonumber\\&\leq \|w\|_\infty\|f\|_\infty|t-s|^{1-\mu_1 H}n^{-\mu_1} M^{\mu_1},
    \end{align}
    for $\mu_1
    \in(0,\frac{1}{2H})$.
    
    Now we consider 
    \begin{align*}
        \delta A_{s,u,t} =& \mE_s\Big[ \int_u^t w_r (f(B^H_r+\mE_s h^n_r)-f(B^H_r+\mE_s h^n_{k_n(r)}) )\d r \Big] \\&- \mE_u\Big[ \int_u^t w_r (f(B^H_r+\mE_u h^n_r)-f(B^H_r+\mE_u h^n_{k_n(r)}) )\d r \Big]
    \end{align*}
    for $(s,u,t)\in[0,1]_\leq^3$, that is $0\le s\le u \le t \le1$. 
    
    Let us first consider the case $t-s\ge n^{-1}$. 
Since $\mE_s h^n_r,\mE_s h^n_{k_n(r)}\in \mathcal{F}_s\subseteq \mathcal{F}_u$,
    \begin{align*}
        \mE_s\delta A_{s,u,t} =& \int_u^tw_r\mE_s\mE_u\big(f(B_r^H+\mE_s h^n_r)-f(B_r^H+\E_s h^n_{k_n(r)})\big) \d r\\&- \int_u^tw_r\mE_s\mE_u\big(f(B_r^H+\mE_u h^n_{r})-f(B_r^H+\E_u h^n_{k_n(r)})\big)\big)\d r.
    \end{align*}
Then, by \eqref{ine:regu-Pt},
        \begin{align*}
        &|\mE_s\delta A_{s,u,t}| \\\le& \|w\|_\infty\mE_s\big|\int_u^t\mE_u\big(f(B_r^H+\mE_s h^n_r)-f(B_r^H+\mE_s h^n_{k_n(r)})\big)\big| \\&+ \|w\|_\infty\mE_s\big|\int_u^t\mE_u\big(f(B_r^H+\E_u h^n_r)-f(B_r^H+\E_u h^n_{k_n(r)})\big)\big)\d r
       \big| 
       \\\leq& N\|w\|_\infty \|f\|_\infty \mE_s \int_u^t |\mE_s h^n_r-\E_s h^n_{k_n(r)}||r-s|^{- H}\d r\\&+N\|w\|_\infty\|f\|_\infty \mE_s\int_u^t \big|\mE_u h^n_r-\E_u h^n_{k_n(r)}||r-u|^{-H}\d r.
    \end{align*}    
    From \eqref{eq:disc_psi} and since $n^{-1}<t-s$, we have
\begin{align*}
        |\mE_s\delta A_{s,u,t}| \leq& N\|f\|_\infty \|b\|_\infty (t-s)^{1-H}n^{-1}K\\\leq& N\|f\|_\infty \|b\|_\infty (t-s)^{2-H-\mu_2H}n^{-\mu_2 H}M.
    \end{align*}
 
    On the other hand, if $t-s\leq n^{-1}$, then
    we can proceed with the 2-points approximation: by \eqref{ine:regu-Pt},
        \begin{align*}
        &|\mE_s\delta A_{s,u,t}| \\\le& \|w\|_\infty\mE_s\big|\int_u^t\mE_u\big(f(B_r^H+\mE_s h^n_r)-f(B_r^H+\|w\|_\infty\E_u h^n_r)\big)\big| \\&+ \mE_s\big|\int_u^tw_r\mE_u\big(f(B_r^H+\mE_s h^n_{k_n(r)})-f(B_r^H+\E_u h^n_{k_n(r)})\big)\big)\d r
       \big| 
       \\\leq& N\|w\|_\infty \|f\|_\infty \mE_s \int_u^t |\mE_s h^n_r-\E_u h^n_r||r-u|^{- H}\d r\\&+N\|w\|_\infty\|f\|_\infty \mE_s\int_u^t \big|\mE_s h^n_{k_n(r)}-\E_u h^n_{k_n(r)}||r-u|^{-H}\d r.
    \end{align*}
    Again noticing that $|\mE_s Y - \mE_u Y|= |\mE_u (Y-\mE_s Y)|\leq \mE_u |Y-\mE_s Y|$ by conditional Jensen inequality and since $s\le u$, we now apply \eqref{eq:stoc_psi0} and \eqref{eq:disch} and get
    \begin{align*}
        &|\mE_s\delta A_{s,u,t}| \\\le& 
         N\|w\|_\infty\|f\|_\infty \int_u^t |r-s||r-u|^{- H}M\d r\\&+C\|f\|_\infty \int_u^t |r-s| |r-u|^{- H}M\d r.
         \\\leq& N\|w\|_\infty\|f\|_\infty |t-s|^{2-H}M.
    \end{align*}
    Therefore, since $t-s\le n^{-1} $,
    \begin{align*}
        &|\mE_s\delta A_{s,u,t}| \leq N\|w\|_\infty\|f\|_\infty n^{-\mu_2H} |t-s|^{2-H(\mu_2+1)},
    \end{align*}
    similarly as above. 
    
{Moreover we clearly have that $\mathcal{A}$ is an adapted process, $\mathcal{A}_0=0$ and, by \eqref{eq:stoc_psi0} and \eqref{eq:disc_psi}, assuming that $f\in C^1(\R^d)$
    \begin{align*}
     |\mathcal{A}_t-\mathcal{A}_s-A_{s,t}|
     & \leq \|f\|_{\infty}\|w\|_\infty |t-s|,\\
     |\mE_s[\mathcal{A}_t-\mathcal{A}_s-A_{s,t}]|&
     \leq \|f\|_{C^1}\|w\|_\infty  |t-s|^{2}M,
    \end{align*}
    for any $(s,t)\in[0,1]^2_\leq$. 

Then \cref{lemm:sewing-lemm} \eqref{lem:sewing-est-3} gives \eqref{est:expSSL-S21}}.
 \end{proof}
\begin{remark}
     Notice that \eqref{est:expSSL-S21} does not depend on the $C^1$ norm of $f$. 
\end{remark}

%\begin{corollary}\label{cor:est-weight21}
% Assume the same hypothesis as the previous \cref{lem:S21}. 
%    Then there exists a constant $N=N(m,\mu_1,\mu_2)>0$ so that for any $\lambda>0$ and $(s,t)\in[0,1]_\leq^2$ we have for any $
%    \tilde\eta\leq 1-\mu_1 H$
%    \begin{align}
%         \label{est:reg-e_new}
%         \big\|\int_s^t e^{-\lambda(t-r)}(b(B_r+\psi^n_r)-b(B_{r}+\psi^n_{k_n(r)}))\d r\big\|_{L^m(\Omega)}
%     \leq&N\|b\|_\infty|t-s|^{\tilde\eta}\big(\lambda^{-(1-H{\mu_1}-\tilde\eta)} n^{-\mu_1}K^{\mu_1}
%     \nonumber\\&\qquad\qquad\qquad+ n^{-\mu_2 H} \lambda^{-(2-(\mu_2+1)H-\tilde\eta)}K\big).  
%     \end{align}
%\end{corollary}

\subsubsection{(Discretization of the fractional Brownian noise)}
% For some given constants $\mu_1$ and $\mu_2$, let us introduce the process 
% $$ \xi_s:=\sup_{\substack{(u,t)\in[s+n^{-1},1]_\leq^2\\|t-u|\le n^{-1}}}\Big\{\frac{|\E_s(B^H_t-B^H_u)|}{n^{-\mu_1 H}|t-s|^{(1-\mu_1) H}},\frac{|\E_s(B^H_t-B^H_u)|}{n^{-\mu_2 H}|t-s|^{(1-\mu_2) H}}\Big\}, \quad \forall s\in[0,1-n^{-1}]$$
% and the set for some $K>1$ (chosen later)
% $$
% A_K:=\{\sup_{s\in[0,1]}{\xi_s}\le K\},\quad i.e. \quad A_K^c:=\{\sup_{s\in[0,1]}{\xi_s}> K\}.
% $$

{
We fix $\eps\in(0,H)$. 
Let $C_1>0$ be the constant from Lemma \ref{lems:BDG} (see \eqref{est:moments-increments}). Then we introduce the process 
$$ \xi_s:=\sup_{\substack{(u,t)\in[s,1]_\leq^2}} \frac{|\E_s(B^H_t-B^H_u)|}{2\sqrt{C_1}|t-u|^{ H-\eps}}%\sup_{\substack{(u,t)\in[s+n^{-1},1]_\leq^2\\|t-u|\le n^{-1}}} \frac{|\E_s(B^H_t-B^H_u)|}{2\sqrt{C_1}|t-u|^{ H-\eps}},\qquad s\in[0,1-n^{-1}]
,\qquad s\in[0,1),$$
and for any constant $K>1$ we set 
$$
A_K:=\{\sup_{s\in[0,1]}{\xi_s}\le K\},\quad i.e. \quad A_K^c:=\{\sup_{s\in[0,1]}{\xi_s}> K\}.
$$
\begin{lemma}\label{lem:Gaussian}
    For any $K>0$ there exists a constant $N=N(\eps)>0$ such that
    \begin{equation}
        \P(A_K^c) \leq N \exp(-K^2)
        %\Big(-\frac{K^2}{4}\Big). 
    \end{equation}
\end{lemma}

\begin{proof}
Fix $s\in[0,1-\frac1n)$ and let $Y_t:=\E_s B_t$  %For the sake of brevity, let us also call the set of parameters $$\mathcal{T}:=\{(u,t)\in[s+n^{-1},1]_\leq^2 : |t-u|\le n^{-1}\}.$$
and
$$
F:=\int_0^1\int_0^1 \exp\Big(\frac{|Y_t-Y_u|^2}{4C_1|t-u|^{2H}}\Big) \d u \d t+1.
$$
It is easy to see $X_t-X_u$ is a Gaussian field in the parameters $u,t$ (it follows, for instance, from the integral representation for $B^H$ \eqref{def:fBM-Hsmall1} as a stochastic integral of a deterministic kernel). Moreover
$$
\|\E_s (B_t-B_u)\|_{L^2(\Omega)}^2\le 
\| (B_t-B_u)\|_{L^2(\Omega)}^2\leq C_1(t-u)^{2H}.
$$
Hence, for any $(u,t)\in\cT$, the random variable $$\frac{Y_t-Y_u}{4\sqrt{C_1}(t-u)^{H}}$$ is normally distributed, with $0$ mean and variance bounded by $\frac14$. Then it follows from Fubini theorem that $\E F \le N$.

By Garsia–Rodemich–Rumsey inequality (\cite[Lemma 1.1]{GRR}), % with $\Psi(x):=e^{x^2}$ and $p(t)=t^{H}$. Then $\Psi^{-1}(x)=(\log (x))^{1/2}$.
it follows that for any $(u,t)\in\cT$, 
\begin{align*}
|Y_t-Y_u|\le&  2\sqrt{C_1} N \int_0^{t-u} (\log F +2|\log u'|))^{1/2}{u'}^{H-1} \d u'\\\le& 2\sqrt{C_1} N (\log F)^{1/2}(t-u)^{H}+2\sqrt{C_1} N (t-u)^{H-\eps} 
\\\leq&\le 2\sqrt{C_1} N  (\log F)^{1/2}(t-u)^{H-\eps} \qquad\text{$\mP$-a.s.,}  
\end{align*}
where we used the elementary inequality
$|\log x|^{\frac12}\le (2e\delta)^{-1} x^{-\delta}$, for any $x,\delta>0$.
Therefore
% $$
% \frac{|X_t-X_u|}{|t-u|^{H-\eps}}\le C (\log F)^{1/2}.
% $$
% Hence
$$
\sup_{(u,t)\in\mathcal{T}}\frac{|Y_t-Y_u|}{2\sqrt{C_1}|t-u|^{H-\eps}}\le N (\log F)^{1/2}, 
$$
and 
\begin{equation}\label{est:exp-bound-X}
\E \exp\Big(\sup_{(u,t)\in\mathcal{T}} \frac{|Y_t-Y_u|^2}{4C_1|t-u|^{2(H-\eps)}}\Big)\le N\E \exp({ \log F})<+\infty.     
\end{equation}

Then, by Chebyshev inequality and \eqref{est:exp-bound-X} we get
\begin{align*}
\P(A_K^c)=&\P\big( \sup_{(u,t)\in\mathcal{T}} \frac{|Y_t-Y_u|}{2\sqrt{C_1}|t-u|^{H-\eps}}\ge K\big)\\\le& \E \exp\Big(\sup_{(u,t)\in\mathcal{T}} \frac{|Y_t-Y_u|^2}{4C_1|t-u|^{2(H-\eps)}}\Big)\exp(-K^2)%\Big(-\frac{K^2}{4}\Big)
\\\leq&N\exp(-K^2).%\Big(-\frac{K^2}{4}\Big).
\end{align*}
\end{proof}}

\begin{lemma}\label{lem:S22}
    Let $ \mu_1\in(0,\frac{1}{2H}),\mu_2\in(0,\frac{1-H}{H})$. Let $f\in C^1(\R^d)$ %$f:\mR^d\to\mR^d$ be a bounded measurable function 
    and $w:[0,1]\to \mR_+$ be a bounded continuous function.  For any $n\in\N$, let $h^n:[0,1]\times\Omega\to\mR^d$ be a measurable process and $M>0$ a constant such that, %for any $r\in[s,t]$,
    \begin{align}
        | h^n_{k_n(t)} -\mE_s h^n_{k_n(t)} |& \le |t-s|M, \label{eq:disc_h}
        % \\
        %  \|\psi^n_{k_n(t)}-\xi^n_{k_n(t)}\|_{L^m(\Omega)}&\leq t K \label{eq:approx_psi}
    \end{align}
    Moreover, for any $t\geq\frac1n$, let 
    \begin{equation}\label{eq:xi_measurable}
    	h^n_{k_n(t)}\in \mathcal{F}_{k_n(t)-\frac1n} .
    \end{equation}
    %{Moreover, let $f\in C^1(\R^d)$.}
   Then  there exist constants {$N=N(\mu_1,\mu_2,\eps)>0$ and $\mu=\mu(\mu_1,\mu_2,\eps)>0$}%\todo{double check} 
   such that for any $(s,t)\in[0,1]_\leq^2$,  we have 
    \begin{align} \label{est:expSSL-S22}  
    \mE\mathbb{I}_{A_K}\exp\Bigl(\mu\frac{|\int_s^t w_r(f(B^H_r+h^n_{k_n(r)}) - f(B^H_{k_n(r)}+h^n_{k_n(r)}))\d r|^2}{\|w\|_\infty^2 \|f\|_\infty^2 M^2K^2\big( n^{-\mu_1H} |t-s|^{1-\mu_1H}+  n^{-\mu_2H}(t-s)^{2-\mu_2H-H} \big)^2}\Bigr)\leq N.%\big\| & \int_s^t w_r (f(B_{r}+h^n_{k_n(r)})-f(B_{k_n(r)}+h^n_{k_n(r)}))\d r\big\|_{L^m(\Omega)}
 % \nonumber\\  \leq&N\|w\|_\infty \|f\|_\infty\big(n^{-\mu_1 H}|t-s|^{1-\mu_1 H}+n^{-\mu_2 H}|t-s|^{2-(\mu_2+1)H}\Gamma\big). \label{est:SSL-S22}  
    \end{align}
   
\end{lemma}
    \begin{proof}
Let us introduce a $(\cF_t)$-stopping time 
\begin{align*}
    \tau_K:=\inf\{0<t\leq 1:\xi_t>K\}. 
\end{align*}
Then, by definition, if $s+n^{-1}\leq t,u<\tau_k, |t-u|\leq n^{-1}, $ we have
\begin{equation}\label{est:on-AK}
    {|\E_s(B^H_t-B^H_u)|}\leq N|t-u|^{ H-\eps}\leq N n^{-\gamma H}|t-s|^{ (1-\gamma)H-\eps},
\end{equation}
for any $\gamma\in[0,1]$ such that $(1-\gamma)H\geq\eps$; we will use $\gamma=\mu_1,\mu_2$.

Notice \eqref{est:expSSL-S22} can be implied by the following estimate
\begin{align}\label{est:expSSL-tau}
  \mE\exp\Bigl(\mu\frac{|\int_{s\wedge\tau_K}^{t\wedge\tau_K}w_r(f(B^H_r+h^n_{k_n(r)}) - f(B^H_{k_n(r)}+h^n_{k_n(r)}))\d r|^2}{\|w\|_\infty^2 \|f\|_\infty^2 M^2K^2\big( n^{-\mu_1H} |t-s|^{1-\mu_1H-\eps}+  n^{-\mu_2H}(t-s)^{2-(\mu_2+1)H-\eps} \big)^2}\Bigr)\leq N.  
\end{align}
In the following we show \eqref{est:expSSL-tau} via stochastic sewing \cref{lemm:sewing-lemm}. 
%{\color{red} For this,  again, we only show the case $f\in C^1$, since the general case follows from Step 2 and Step 3 of the proof of \cref{lem:reg_new}.} 
    Introduce
    \begin{align*}
       \mathcal{A}_t &: = \int_{0}^{t\wedge\tau_K} w_r(f(B^H_r+h^n_{k_n(r)}) - f(B^H_{k_n(r)}+h^n_{k_n(r)}))\d r,\\
    A_{s,t}&:=\int_{s\wedge\tau_K}^{t\wedge\tau_K} \E_s \big( w_r(f(B^H_r+\E_s h^n_{k_n(r)}) - f(B^H_{k_n(r)}+\E_s h^n_{k_n(r)})\big)\d r.
   \end{align*}
    First, we consider the case $t\ge k_n(s)+ \frac{2}{n}$. Observe
    \begin{align*}
        |A_{s,t}|\le &\|w\|_\infty\int_{s\wedge\tau_K}^{(k_n(s)+2/n)\wedge\tau_K}|\E_s\big( (f(B^H_r+\E_s h^n_{k_n(r)}) - f(B^H_{k_n(r)}+\E_s h^n_{k_n(r)})\big)|\d s \\&+ \|w\|_\infty\int^{t\wedge\tau_K}_{(k_n(s)+2/n)\wedge\tau_K}|\E_s\big( f(B^H_r+\E_s h^n_{k_n(r)}) - f(B^H_{k_n(r)}+\E_s h^n_{k_n(r)})\big)|\d s =:I_1+I_2.
    \end{align*}
    By boundedness of $f$ and the fact $n^{-1}<|t-s|$,
    \begin{equation*}
        I_1\le N \|w\|_\infty \|f\|_\infty n^{-\mu_1H} |t-s|^{1-\mu_1H}.
    \end{equation*}
    
    By Lemma \ref{lems:BDG}-\textit{(ii)} %\cite[Proposition 3.6 - (iii)]{BDG} 
    we have
    \begin{align*}
        I_2\le &
        \|w\|_\infty\int^{t\wedge\tau_K}_{(k_n(s)+2/n)\wedge\tau_K}\big| \mathcal{P}_{c^2(s,r)}f(\E_s B^H_r+\E_s h^n_{k_n(r)}) 
        		- \mathcal{P}_{c^2(s,r)}f(\E_s B^H_{k_n(r)}+\E_s h^n_{k_n(r)})\big|\d r \\
        &+\|w\|_\infty\int^{t\wedge\tau_K}_{(k_n(s)+2/n)\wedge\tau_K}\big| \mathcal{P}_{c^2(s,r)}f(\E_s B^H_{k_n(r)}+\E_s h^n_{k_n(r)})
        		- \mathcal{P}_{c^2(s,k_n(r))}f(\E_sB^H_{k_n(r)}+\E_s h^n_{k_n(r)})\big|\d r\\
		=&:I_{21} + I_{22}.
    \end{align*}
    By Lemma \ref{lems:BDG}-\textit{(iv)}, %\cite[Proposition 3.7-(i)]{BDG}, 
    (noticing that $r-k_n(r)<k_n(r)-s$ for any $r\in(k_n(s)+ \frac{2}{n},t)$) and \eqref{est:on-AK}
    %the definition of $\tau_K$
    \begin{align*}
        |I_{21}|\le &\|w\|_\infty\int^{t\wedge\tau_K}_{(k_n(s)+2/n)\wedge\tau_K} \|\nabla\mathcal{P}_{c^2(s,r)}f\|_\infty |\E_s (B_r - B_{k_n(r)})| \d r%\\\le&NK\|w\|_\infty\|f\|_\infty\int_{k_n(s)+2/n}^t |r-s|^{-H} |r-k_n(r)| |r-s|^{H-1}  \d r
        \\\le&KN\|w\|_\infty\|f\|_\infty n^{-\mu_1H}\int_{k_n(s)+2/n}^t |r-s|^{-H} |r-s|^{H-\mu_1H-\eps}  \d r\\\le&KN\|w\|_\infty\|f\|_\infty n^{-\mu_1H}|t-s|^{1-\mu_1H-\eps}.
    \end{align*}
    By Lemma \ref{lems:BDG}-\textit{(v)}%\cite[Proposition 3.7 - (ii), Proposition 3.6 - (iv)]{BDG}
    \begin{align*}
        |I_{22}| \le & \|w\|_\infty \|f\|_\infty\int_{k_n(s)+2/n}^t c^2(s,k_n(r))^{-1}|c^2(s,r)-c^2(s,k_n(r))|\d r\\\le & N \|w\|_\infty \|f\|_\infty\int_{k_n(s)+2/n}^t |r-s|^{-2H}|r-k_n(r)||r-s|^{2H-1} \d r\\\le & N \|w\|_\infty \|f\|_\infty\int_{k_n(s)+2/n}^t n^{-\mu_1H}|r-s|^{-\mu_1H} \d r\\\le & N \|w\|_\infty \|f\|_\infty n^{-\mu_1H}|t-s|^{1-\mu_1H},
    \end{align*}
    (notice that (1) $r-k_n(r)<k_n(r)-s$ for any $r\in(k_n(s)+ \frac{2}{n},t)$, % as we need to apply \cite[Proposition 3.6 - (iv)]{BDG}, 
    and (2) we have used the fact that $r-s=(r-k_n(r))+(k_n(r)-s)\le 2(k_n(r)-s)$).
    Then, collecting the estimates for $I_1,I_{21}$ and $I_{22}$ we get%\todo{to be revise}
    \begin{equation}\label{est:A-S22}
       |A_{s,t}|\le NK\|w\|_\infty\|f\|_\infty n^{-\mu_1H}|t-s|^{1-\mu_1H-\eps}.
    \end{equation}

    On the other hand, for any $(s,u,t)\in[0,1]^3_\leq$, %$0\le s\le u \le t\le1$,
    \begin{align*}
        \delta A_{s,u,t} =& \int_{u\wedge\tau_K}^{t\wedge\tau_K} \E_s  \big( w_r ( f(B^H_r+\E_s h^n_{k_n(r)}) - f(B^H_{k_n(r)}+\E_s h^n_{k_n(r)}))\big)\d r \\
        	&-\int_{u\wedge\tau_K}^{t\wedge\tau_K} \E_u  \big(w_r ( f(B^H_r+\E_u h^n_{k_n(r)}) - f(B^H_{k_n(r)}+\E_u h^n_{k_n(r)}))\big)\d r.
    \end{align*}
	Without loss of generality we assume that $t>k_n(u)+\frac{2}{n}$ since the other case can be shown similar to $J_2$. We consider
	\begin{align*}
		\E_s\delta A_{s,u,t} =& \E_s\Big(\int_{(k_n(u)+\frac2n)\wedge\tau_K}^{t\wedge\tau_K} \E_s\E_u \big(w_r(f(B^H_r+\E_s h^n_{k_n(r)}) - f(B^H_{k_n(r)}+\E_s h^n_{k_n(r)}))\big)\d r \\
			&-\int_{(k_n(u)+\frac2n)\wedge\tau_K}^{t\wedge\tau_K}  \E_u  \big(w_r(f(B^H_r+\E_u h^n_{k_n(r)}) - f(B^H_{k_n(r)}+\E_u h^n_{k_n(r)}))\big)\d r\Big)\\
			&+\E_s\Big(\int^{(k_n(u)+\frac2n)\wedge\tau_K}_{u\wedge\tau_K}  \E_s \big( w_r(f(B^H_r+\E_s h^n_{k_n(r)}) - f(B^H_{k_n(r)}+\E_s h^n_{k_n(r)}))\big)\d r \\
			&\quad-\int^{(k_n(u)+\frac2n)\wedge\tau_K}_{u\wedge\tau_K} \E_u \big( w_r(f(B^H_r+\E_u h^n_{k_n(r)}) - f(B^H_{k_n(r)}+\E_u h^n_{k_n(r)}))\big)\d r\Big)\\
			=&:J_1 + J_2.
	\end{align*}
    %\todo{Here is overlap of the notations $I_1$ and $I_2$ in one proof, you may need to introduce  new term indexes, such as $I_3$....}
	Let us first consider $J_1$. We notice that, for any $r\in[k_n(u)+\frac2n,t]$, we have
	\begin{equation}
		k_n(r)\geq k_n(u)+\frac2n > u +\frac1n \geq s +\frac1n.
	\end{equation}
	Then we can apply Lemma \ref{lems:BDG}-\textit{(ii)} %\cite[Proposition 3.6 - (iii)]{BDG} 
    and triangle inequality to get
	\begin{align*}
		| J_1 | \leq &\|w_r\|_\infty \mE_{s}\int_{(k_n(u)+\frac2n)\wedge\tau_K}^{t\wedge\tau_K} \Big|\mathcal{P}_{c^2(u,r)}f(\mE_{u}B^H_r+\mE_{s}h^n_{k_n(r)}) -
			\mathcal{P}_{c^2(u,k_n(r))}f(\mE_{u}B^H_{k_n(r)}+\mE_{s} h^n_{k_n(r)})\\
			&\qquad\qquad\quad		-\mathcal{P}_{c^2(u,r)}f(\mE_{u}B^H_r+\mE_{u}h^n_{k_n(r)})  
            +\mathcal{P}_{c^2(u,k_n(r))}f(\mE_{u}B^H_{k_n(r)}+\mE_{u} h^n_{k_n(r)}) \Big|\d r\\
		\leq &J_{11}+J_{12},
	\end{align*}
    where
    \begin{align*}
		 J_{11} :=&\|w_r\|_\infty \mE_{s}\int_{(k_n(u)+\frac2n)\wedge\tau_K}^{t\wedge\tau_K} \Big|\mathcal{P}_{c^2(u,r)}f(\mE_{u}B^H_r+\mE_{s}h^n_{k_n(r)}) -
        \mathcal{P}_{c^2(u,r)}f(\mE_{u}B^H_{k_n(r)}+\mE_{s} h^n_{k_n(r)})\\
		&\qquad\qquad\quad		-\mathcal{P}_{c^2(u,r)}f(\mE_{u}B^H_r+\mE_{u}h^n_{k_n(r)})  
        +\mathcal{P}_{c^2(u,r)}f(\mE_{u}B^H_{k_n(r)}+\mE_{u} h^n_{k_n(r)}) \Big|\d r 
	\end{align*}
    and
    \begin{align*}
		 J_{12} :=& \|w_r\|_\infty \mE_{s}\int_{(k_n(u)+\frac2n)\wedge\tau_K}^{t\wedge\tau_K} \Big|\mathcal{P}_{c^2(u,r)}f(\mE_{u}B^H_{k_n(r)}+\mE_{s}h^n_{k_n(r)}) -
        \mathcal{P}_{c^2(u,k_n(r))}f(\mE_{u}B^H_{k_n(r)}+\mE_{s} h^n_{k_n(r)})\\
		&\qquad\qquad\quad		-\mathcal{P}_{c^2(u,r)}f(\mE_{u}B^H_{k_n(r)}+\mE_{u}h^n_{k_n(r)})
        +\mathcal{P}_{c^2(u,k_n(r))}f(\mE_{u}B^H_{k_n(r)}+\mE_{u} h^n_{k_n(r)}) \Big|\d r.
	\end{align*}

By the four points approximation (\cref{lem:4-points}) and \eqref{est:on-AK}%the definition of $\tau_K$ 
we have
	\begin{align*}
	J_{11}  \leq 
    &\|w_r\|_\infty \| f \|_\infty \int_{(k_n(u)+\frac2n)\wedge\tau_K}^{t\wedge\tau_K} (r-u)^{-2H} \mE_s|\mE_{u}B^H_r-\mE_{u}B^H_{k_n(r)}| |\mE_{u}h^n_{k_n(r)}-\mE_{s}h^n_{k_n(r)}| \d r\\ \leq 
	&\|w_r\|_\infty M \| f \|_\infty K\int_{k_n(u)+\frac2n}^{t}  (r-u)^{-2H} n^{-\mu_2 H} (r-s)^{(1-\mu_2)H-\eps} (u-s) \d r\\
    \leq &\|w_r\|_\infty M \| f \|_\infty K n^{-\mu_2 H} (t-s)^{2-(1+\mu_2)H-\eps}.
	\end{align*}    
	% Then, since $r- k_n(r)<\frac1n<k_n(r)-s$ for $r>k_n(u)+\frac2n$, by \eqref{eq:disc_stoc_cont_xi} and by \eqref{eq:increments-A_K}, we have
 %    %\todo{$|\E_s (B_r - B_{k_n(r)})|$ }
	% \begin{align*}
	% 	\| J_{11}\|_{L^m(\Omega)|} \leq& \|w_r\|_\infty M \| f \|_\infty  \int_{k_n(u)+\frac2n}^{t} (r-s)^{-2H} |\E_s (B_r - B_{k_n(r)})| |r-s| \mathbbm{1}_{A_K} \d r\\\leq& \|w_r\|_\infty M \| f \|_\infty K \int_{u}^{t} (r-s)^{-2H} |r-{k_n(r)}||r-s|^{H-1} |r-s| \d r\\\leq	& \|w_r\|_\infty M\| f \|_\infty K n^{-\mu_2 H}(t-s)^{2-\mu_2H-H}.
	% \end{align*}
	On the other hand, by Lemma \ref{lems:BDG}-\textit{(v)} %\cite[Proposition 3.7 - (ii)]{BDG} 
    and \eqref{eq:disc_h},
	\begin{align*}
		|J_{12}|\leq &	 \|w\|_\infty \int_{(k_n(u)+\frac2n)\wedge\tau_K}^{t\wedge\tau_K}  \| \mathcal{P}_{c^2(u,r)}f 
				-\mathcal{P}_{c^2(u,k_n(r))}f\|_{C^1} \mE_s|h^n_{k_n(r)}-\mE_{u}h^n_{k_n(r)}| \d r\\
       			%\leq 	& \|w\|_\infty\|f\|_\infty M 	\int_{k_n(u)+\frac2n}^{t} |c^2(u,k_n(r))|^{-\frac12-\mu_2H}| c^2(u,r)-c^2(u,k_n(r))|^{\mu_2H} |r-s| \d r\\
       		 %\leq 	& \|w\|_\infty\|f\|_\infty M \int_{k_n(u)+\frac2n}^{t} |k_n(r)-u|^{-H-2\mu_2H^2} | r-k_n(r)|^{1-\mu_2H-H}|r-u|^{(2H-1)(\mu_2H)} |r-s| \d r\\
             \leq 	& \|w\|_\infty\|f\|_\infty M \int_{k_n(u)+\frac2n}^{t} |r-u|^{-H-1} | r-k_n(r)| |r-s| \d r\\
		\leq 	& \|w\|_\infty\|f\|_\infty M (t-s)^{2-\mu_2H-H} n^{-\mu_2H}.
	\end{align*}
	Now we consider $J_2$ in two separate cases. Recall that for this term we have $r\in [u, k_n(r)+\frac2n]$.
	
	First, we assume $k_n(u)-\frac1n>s$. Notice that clearly in this case $n^{-1}<t-s$. 
	We recall that $h^n_{k_n(r)}\in m\mathcal{F}_{k_n(r)-\frac1n}$. 
	Then we can apply Lemma \ref{lems:BDG}-\textit{(ii)} %\cite[Proposition 3.6 - (iii)]{BDG} 
    and get 
	\begin{align*}
		J_2 =		&  \E_s \int^{(k_n(u)+\frac2n)\wedge\tau_K}_{u\wedge\tau_K} w_r \E_{k_n(r)-\frac1n}\Big( f(B^H_r+\E_s h^n_{k_n(r)}) - f(B^H_{k_n(r)}+\E_s h^n_{k_n(r)}) \\
        &\qquad - f(B^H_r+\E_u h^n_{k_n(r)}) + f(B^H_{k_n(r)}+\E_u h^n_{k_n(r)})\Big)\d r \\
			 = 	&\E_s \int_u^{k_n(u)+\frac2n}  w_r\Big(\mathcal{P}_{c^2(k_n(r)-\frac1n,r)}f(\mE_{k_n(r)-\frac1n}B^H_r+\mE_{s}h^n_{k_n(r)}) \\
				&\qquad\qquad\qquad		-\mathcal{P}_{c^2(k_n(r)-\frac1n,k_n(r))}f(\mE_{k_n(r)-\frac1n}B^H_{k_n(r)}+\mE_{s} h^n_{k_n(r)})\\
				&\qquad\qquad\qquad		-\mathcal{P}_{c^2(k_n(r)-\frac1n,r)}f(\mE_{k_n(r)-\frac1n}B^H_r+\mE_{s}h^n_{k_n(r)})  \\
				&\qquad\qquad\qquad		+\mathcal{P}_{c^2(k_n(r)-\frac1n,k_n(r))}f(\mE_{k_n(r)-\frac1n}B^H_{k_n(r)}+\mE_{s} h^n_{k_n(r)})\Big) \d r\\
			 = 	&\E_s \int_u^{k_n(u)+\frac2n}  w_r\Big(\mathcal{P}_{c^2(k_n(r)-\frac1n,r)}f(\mE_{k_n(r)-\frac1n}B^H_r+\mE_{s}h^n_{k_n(r)}) \\
				&\qquad\qquad\qquad		-\mathcal{P}_{c^2(k_n(r)-\frac1n,r)}f(\mE_{k_n(r)-\frac1n}B^H_r+\mE_{s}h^n_{k_n(r)}) \Big) \d r\\
				&+\E_s \int_u^{k_n(u)+\frac2n}	w_r\Big(\mathcal{P}_{c^2(0, \frac1n)}f(\mE_{k_n(r)-\frac1n}B^H_{k_n(r)}+\mE_{s} h^n_{k_n(r)})\\
				&\qquad\qquad\qquad		-\mathcal{P}_{c^2(0, \frac1n)}f(\mE_{k_n(r)-\frac1n}B^H_{k_n(r)}+\mE_{s} h^n_{k_n(r)})\Big) \d r\\
			=:	& J_{21} + J_{22}. 
	\end{align*}	
	By  \cref{lems:BDG}-\textit{(iv)} %\cite[Proposition 3.7 - (i)]{BDG} 
    and \eqref{eq:disc_h}, we have
	\begin{align*}
		|J_{21}|\leq& N \| w \|_\infty \| f \|_\infty \int_u^{k_n(u)+\frac2n} \|\mathcal{P}_{c^2(k_n(r)-\frac1n,r)}f\|_{C^1} 
			|\mE_{s}h^n_{k_n(r)} - \mE_{u}h^n_{k_n(r)}| \d r\\
			\leq	& N \| w \|_\infty \| f \|_\infty M
			\int_u^{k_n(u)+\frac2n} |c^2(k_n(r)-\frac1n,r)|^{\frac12} (r-u) \d r\\
			\leq	& N \| w \|_\infty \| f \|_\infty M
						\int_u^{k_n(u)+\frac2n} n^H (r-u) \d r\\
						\leq	& N \| w \|_\infty \| f \|_\infty M n^{-\mu_2H} (t-s)^{2-(\mu_2+1)H}.
	\end{align*}
	In the exact same way we can bound $J_{22}$. 
	
	Second, we assume $k_n(u)-\frac1n\leq s$. Recalling that $h^n_{k_n(r)}\in m\mathcal{F}_{k_n(r)-\frac1n}$, we can see that in this case $J_2=0$. 

    Moreover, by \eqref{eq:disc_h} we have    
\begin{align}
    | \mathcal{A}_t-\mathcal{A}_s-A_{s,t}|
     &\leq \|f\|_{\infty}\|w\|_\infty|t-s|,\nn\\
    | \mE_s[\mathcal{A}_t-\mathcal{A}_s-A_{s,t}]|&\leq | \int_s^tw_r\mE_s\big(f(B_r^H+h^n_{k_n(r)})-f(B_r^H+\E_sh^n_{k_n(r)})\big)\d r|\nn\\&\quad\quad+ \vert \int_s^tw_r\mE_s\big(f(B_{k_n(r)}^H+h^n_{k_n(r)})-f(B_{k_n(r)}^H+\E_sh^n_{k_n(r)})\big)\d r\vert\nn\\&\le \|f\|_{C^1}\|w\|_\infty\int_s^t\mE_s| h^n_{k_n(r)} - \mE_s h^n_{k_n(r)}|\d r\nn\\&\leq \|f\|_{C^1}\|w\|_\infty M  |t-s|^{2},
    \end{align}
        for any $(s,t)\in[0,1]^2_\leq$.  
    Moreover we clearly have that $\mathcal{A}$ is an adapted process, $\mathcal{A}_0=0$, then \cref{lemm:sewing-lemm} \eqref{lem:sewing-est-3} gives \eqref{est:expSSL-S22}.  
    \end{proof}
    % \begin{remark}
    % Notice that \eqref{est:expSSL-S21} does not depend on the $C^1$ norm of $f$. 
    % \end{remark}
\begin{corollary}\label{cor:S22} 
    Suppose the conditions from \cref{lem:S22} hold.  
     Then  there exist constants $\mu, N>0$ depending only on $\mu_1,\mu_2, \eps$, such that for any $(s,t)\in[0,1]_\leq^2$, for $K$ be
     \begin{align}
         \label{con:K}K=\frac{|t-s|^\frac{1}{2}}{M^\frac{1}{2}\big( n^{-\mu_1H} |t-s|^{1-\mu_1H-\eps}+  n^{-\mu_2H}(t-s)^{2-(\mu_2+1)H-\eps} \big)^\frac{1}{2}},
     \end{align}
     we have
    \begin{align} \label{est:exp-S22}  
    \mE\exp\Bigl(\mu\frac{|\int_s^t w_r(f(B^H_r+h^n_{k_n(r)}) - f(B^H_{k_n(r)}+h^n_{k_n(r)}))\d r|^2}{\|w\|_\infty^2 \|f\|_\infty^2 M^2K^2\big( n^{-\mu_1H} |t-s|^{1-\mu_1H-\eps}+  n^{-\mu_2H}(t-s)^{2-(\mu_2+1)H-\eps} \big)^2}\Bigr)\leq N.%\big\| & \int_s^t w_r (f(B_{r}+h^n_{k_n(r)})-f(B_{k_n(r)}+h^n_{k_n(r)}))\d r\big\|_{L^m(\Omega)}
 % \nonumber\\  \leq&N\|w\|_\infty \|f\|_\infty\big(n^{-\mu_1 H}|t-s|^{1-\mu_1 H}+n^{-\mu_2 H}|t-s|^{2-(\mu_2+1)H}\Gamma\big). \label{est:SSL-S22}  
    \end{align}
\end{corollary}
    \begin{proof}
       Denote 
        \begin{align*}
            H(s,t):=\exp\Bigl(\mu\frac{|\int_s^t w_r(f(B^H_r+h^n_{k_n(r)}) - f(B^H_{k_n(r)}+h^n_{k_n(r)}))\d r|^2}{\|w\|_\infty^2 \|f\|_\infty^2 M^2K^2\big( n^{-\mu_1H} |t-s|^{1-\mu_1H-\eps}+  n^{-\mu_2H}(t-s)^{2-\mu_2H-H-\eps} \big)^2}\Bigr).
        \end{align*}
       Then we can rewrite \eqref{est:exp-S22}   as 
        \begin{align*}
         \mE    H(s,t)=\mE   \mathbb{I}_{A_K} H(s,t)+\mE   \mathbb{I}_{A_K^c} H(s,t)\leq N. 
        \end{align*}
        Following from \cref{lem:S22} we see that $\mE   \mathbb{I}_{A_K} H(s,t)\leq N$. It is left to show $\mE   \mathbb{I}_{A_K^c} H(s,t)\leq N$.

Since $f$ is bounded, we clearly have $$ H(s,t)\leq \exp(\mu\frac{|t-s|^2}{M^2K^2\big( n^{-\mu_1H} |t-s|^{1-\mu_1H-\eps}+  n^{-\mu_2H}(t-s)^{2-(\mu_2+1)H-\eps} \big)^2}),$$
it yields 
\begin{align*}
    \mE   \mathbb{I}_{A_K^c} H(s,t)\leq &\mP({A_K^c} )\exp(\mu\frac{|t-s|^2}{M^2K^2\big( n^{-\mu_1H} |t-s|^{1-\mu_1H-\eps}+  n^{-\mu_2H}(t-s)^{2-(\mu_2+1)-\eps} \big)^2})
    \\\lesssim& {\exp\big(-K^2+\mu\frac{|t-s|^2}{M^2K^2\big( n^{-\mu_1H} |t-s|^{1-\mu_1H-\eps}+  n^{-\mu_2H}(t-s)^{2-(\mu_2+1)H-\eps} \big)^2}\big)}
   % \\\lesssim&\mP({A_K^c} )\exp(\mu\frac{|t-s|}{M^2K^2\big( n^{-\mu_1H} |t-s|^{1-\mu_1H}+  n^{-\mu_2H}(t-s)^{2-\mu_2H-H} \big)^2}).
\end{align*}
        where we applied the fact that $\mP({A_K^c} )\lesssim \exp(-K^2)$ from \cref{lem:Gaussian}.
For the $K$ from \eqref{con:K} we have %Since our $K$ is a arbitrary number, we can fix it so that
\begin{align*}
   -K^2+\mu\frac{|t-s|^2}{M^2K^2\big( n^{-\mu_1H} |t-s|^{1-\mu_1H-\eps}+  n^{-\mu_2H}(t-s)^{2-(\mu_2+1)H-\eps} \big)^2}=0, 
\end{align*}
that is 
\begin{align*}\mE   \mathbb{I}_{A_K^c} H(s,t)\leq N.
   % K= \frac{|t-s|^\frac{1}{2}}{M\big( n^{-\mu_1H} |t-s|^{1-\mu_1H}+  n^{-\mu_2H}(t-s)^{2-\mu_2H-H} \big)^\frac{1}{2}}.
\end{align*}
Hence we show the desired result.
    \end{proof}

\begin{corollary}
    \label{lem:partial-Gir}    Let $ \mu_1\in(0,\frac{1}{2H}),\mu_2\in(0,\frac{1-H}{H})$. Let $f\in C^1(\R^d)$ %$f:\mR^d\to\mR^d$ be a bounded measurable function 
    and $w:[0,1]\to \mR_+$ be a bounded continuous function.  For any $n\in\N$, let $h^n:[0,1]\times\Omega\to\mR^d$ be a measurable process and $M>0$ a constant such that \eqref{eq:disc_psi}, \eqref{eq:stoc_psi0}, \eqref{eq:disch} and \eqref{eq:disc_h}, \eqref{eq:xi_measurable} hold.
    Then for any $(s,t)\in[0,1]^2_\leq$,  there exist  finite constants $\mu$ and $\Gamma$ depending only on $\mu_1,\mu_2,\eps$ so that 
    \begin{align} \label{est:ver-Gir}
    & \E\exp\Big(\mu\frac{\Bigl|\int_s^t w_r (f(B_{r}+h^n_{r})-f(B_{k_n(r)}+h^n_{k_n(r)}))\d r\Bigr|^2}{\|w\|_\infty^2 \|f\|_\infty^2 M^2K^2\big( n^{-\mu_1H} |t-s|^{1-\mu_1H-\eps}+  n^{-\mu_2H}(t-s)^{2-(\mu_2+1)H-\eps} \big)^2}\big)\leq \Gamma.
    \end{align}
   
\end{corollary} 

\begin{proof} 
\eqref{est:ver-Gir} directly follows from \cref{lem:S21} and \cref{lem:S22} together with triangle inequality.
%Denote 
%\begin{align*}
 %   \cA_t:=&\int_0^t w_r (f(B_{r}+h^n_{r})-f(B_{k_n(r)}+h^n_{k_n(r)}))\d r,\quad t\geq0,\\
    %A_{s,t}:=&\int_s^tw_r\mE_s\big(f(B_r^H+\mE_s\psi^n_r)-f(B_r^H+\mE_s\psi^n_{k_n(r)})\big)\d r\\&+\int_s^t \E_s \big( w_r(f(B^H_r+\E_s h^n_{k_n(r)}) - f(B^H_{k_n(r)}+\E_s h^n_{k_n(r)})\big)\d r,(s,t)\in[0,1]_\leq^2.
%\end{align*}
 % We see that \cref{lem:prelim_S21} and \eqref{lem:prelim_S22} verify all of the conditions from \cref{lem:S21} and \cref{lem:S22} with taking $K=$. Meanwhile we can also conclude that the above $A_{s,t}$ is the unique stochastic sewing germ for $\cA$ here. 

\end{proof}

\begin{remark}
    Notice that the bounds of \eqref{est:expSSL-S21} and \eqref{est:ver-Gir} do not depend on the $C^1$ norm of $f$. 
    \end{remark}

\subsection{Main proofs}\label{sec:mainproof}

We recall the auxiliary control equation of $X^n$ from \eqref{eq:SDE-EM}- 
 $\hat X^n$  the solution to 
\begin{align}
    \label{eq:EM-nt}\d \hat X_t^n=b(\hat  X_{k_n(t)}^n)\d t+\lambda(X_t-\hat  X_t^n)\d t+\d B_t^H,\quad X_0=x_0\in\mR^d,
\end{align}
for some $\lambda>0$ which will be fine chosen later.

The following lemma shows in the end we only need to estimate the distance between $X$
and the coupling process $\hat X^n$.
\begin{lemma} For any $\eta\in(H-\frac{1}{2},1)$, there exists $N=N(\eta)$ so that the following holds
   \begin{align}
    \label{ieq:EM-main}
    \mW(\L(X^n),\L(X))\leq &N\lambda\|\hat X^n-X\|_{L^m(\Omega,C^\eta([0,1]))}+\mE\|\hat X^n-X\|_{C([0,1])}.
  %  \nonumber\\=&:S_1+S_2.
\end{align} 
\end{lemma}

\begin{proof}
We clearly can see 
\begin{align}\label{est_add}
   \mW\big(\L(X^n),\L(X)\big)&\leq  \mW\big(\L(\hat X^n),\L(X)\big)+ \mW\big(\L(X^n),\L(\hat X^n)\big) \nonumber\\&\leq \mW\big(\L(\hat X^n),\L(X)\big)+\mE\|\hat X^n-X\|_{C([0,1])}. 
\end{align}
    Denote $\varphi_t:=\lambda\int_0^tX_s-\hat X_s ds$  and $\tilde B:= B_t+\varphi_t$.  Applying \cref{l:dtv} with taking $\xi=B$ and $\tilde\xi=\tilde B$ we then get 
    \begin{align*}
       d_{TV}(\L(\hat X^n),\L(X))\leq   d_{TV}(\L(B),\L(\tilde B)). 
    \end{align*}
    Further by \cref{p:fbm} and Sobolev embedding, we have for any $\eta>H-\frac{1}{2}$ and $m\geq 2$
    \begin{align*}
        D_{KL}\big(\L(\tilde B_t,t\in[0,1])\|\L( B_t,t\in[0,1])\big)&\leq N\mE \|\phi\|_{W^{\frac12+H+\eps,2}([0,1])}^2
        \\&\leq \lambda^2 N\|\hat X^n-X\|_{L^m(\Omega,C^\eta([0,1]))}^2,
    \end{align*}
together with \eqref{ieq:KL-dv} gives 
    \begin{align*}
        d_{TV}(\L(B),\L(\tilde B))\leq  \lambda N\|\hat X^n-X\|_{L^m(\Omega,C^\eta([0,1]))}.
    \end{align*}
    Therefore 
    \begin{align*}
          d_{TV}(\L(\hat X^n),\L(X))\leq \lambda N\|\hat X^n-X\|_{L^m(\Omega,C^\eta([0,1]))}.
    \end{align*}
    Combining the above with \eqref{est_add} and the relation \eqref{est:W-TV} yields \eqref{ieq:EM-main}.
\end{proof}
%\cref{lemma:first_term} gives 

In the following we estimate the distance between $X$ and $\hat X^n$.  By chain rule we have 
\begin{align*}
    \d \big(e^{\lambda t}(X_t-\hat X_t^n)\big)=e^{\lambda t}(b(X_t)-b(\hat X_{k_n(t)}^n))\d t,
\end{align*}
it gives 
\begin{align*}
X_t-\hat X_t^n=\int_0^t e^{-\lambda (t-r)}(b(X_r)-b(\hat X_{k_n(r)}^n))\d r   
\end{align*}
and therefore for any $(s,t)\in[0,1]$
\begin{align*}
    \big|  &( X_t-\hat X_t^n)-e^{-\lambda (t-s)}( X_s-\hat X_s^n) \big|
    \\&\leq \big|\int_s^te^{-\lambda(t-r)}(b(X_r)-b( X_r^n))\d r\big|+\big|\int_s^te^{-\lambda(t-r)}(b(X_r^n)-b(\hat X_{k_n(r)}^n))\d r\big|.%+\\&=:S^n_{1}(s,t)+S^n_{2}(s,t).
\end{align*}
  %  Observe that for any $(s,t)\in[0,1]$ we have
   % \begin{align}\label{est:cont-X-Xn_new}
    % \big|  ( X_t-\hat X_t^n)-( X_s-\hat X_s^n) \big|\leq  &\big|  ( X_t-\hat X_t^n)-e^{-\lambda (t-s)}( X_s-\hat X_s^n) \big|+ (1-e^{-\lambda (t-s)})\big|  ( X_s-\hat X_s^n) \big|
     %\nonumber\\\leq &S^n_{1}(s,t)+S^n_{2}(s,t)+ \lambda^\eta|t-s|^\eta\big|  ( X_s-\hat X_s^n) \big|.
    %\end{align}
 Observe that for any $(s,t)\in[0,1]$ we have
    \begin{align}\label{est:EM-X-Xn}
     \big|  ( X_t-\hat X_t^n)-( X_s-\hat X_s^n) \big|\nonumber&\leq \big|  ( X_t-\hat X_t^n)-e^{-\lambda (t-s)}( X_s-\hat X_s^n) \big|+ (1-e^{-\lambda (t-s)})\big|  ( X_s-\hat X_s^n) \big|
     \\&\leq S^n_{1}(s,t)+S^n_{2}(s,t)+ \lambda^\eta|t-s|^\eta\big|  ( X_s-\hat X_s^n) \big|.
    \end{align}
    where 
    \begin{align*}
    \varphi_t:=&X_t-B_t^H; \quad \phi_t^n:=X_t^n-B_t^H; \quad \psi_t^n:=\hat X_t^n-B_t^H; \\
       S^n_{1}(s,t):=& \big|\int_s^te^{-\lambda(t-r)}(b(X_r)-b(\hat X_{r}^n))\d r\big|\\=&\big|\int_s^te^{-\lambda(t-r)}(b(B_r+\varphi_r)-b(B_r+\psi^n_r))\d r\big|,\\ 
        S^n_{2}(s,t):=&\big|\int_s^te^{-\lambda(t-r)}(b(\hat X_{r}^n)-b( \hat X_{k_n(r)}^n))\d r\big|
        \\=&\big|\int_s^te^{-\lambda(t-r)}(b(B_r+\psi^n_r)-b(B_{k_n(r)}+\psi^n_{k_n(r)}))\d r\big|.
      %  \\\leq &\big|\int_s^te^{-\lambda(t-r)}(b(B_r+\psi^n_r)-b(B_{r}+\psi^n_{k_n(r)}))\d r\big|\\&+\big|\int_s^te^{-\lambda(t-r)}(b(B_{r}+\psi^n_{k_n(r)})-(B_{k_n(r)}+\psi^n_{k_n(r)}))\d r\big|.%=:S_{21}^n(s,t)+S_{22}^n(s,t).
    \end{align*}
% \textcolor{blue}{here we play the game with paraneters, and do 3 steps: CH, C0, C(H-1/2)}

%We can notice once the conditions for the estimates from \cref{sec:inte} are verified, we can apply these results to estimate $S_1$ and $S_{2}$, for which we state the following lemmas. %For the final proof we will need the following lemmas:

Set
    \begin{equation}\label{def:h}
    	h^n_{t} := \int_0^t b(\hat X_{k_n(r)}^n)dr.
    \end{equation}

\begin{lemma}\label{lem:prelims}
   For any $m\in[1,\infty],n\in\N,$ and $(s,t)\in[0,1]^2_\leq$ we have
\begin{align}\label{est:C1-phi}
    [\varphi]_{L^m(\Omega,C^1[s,t])}&\leq \|b\|_\infty,\\
     \label{est:C1-psi}[\psi^n]_{L^m(\Omega,C^1[s,t])}&\leq\|b\|_\infty+\lambda\|X-\hat X^n\|_{L^m(\Omega; C^0([0,1]))}.
\\
        \| \psi^n_t -\mE_s \psi_t^n \|_{L^m(\Omega)} & \le 2|t-s| (\|b\|_{\infty}+ \lambda  \|X-\hat X^n\|_{L^m(\Omega; C^0([0,1]))}),%\sup_{r\in[s,t]}\|X_r-\hat X_r^n\|_{L^m(\Omega)},
        \label{eq:stoc_cont_psi}\\
        \| \psi^n_{k_n(t)} -\mE_s \psi^n_{k_n(t)} \|_{L^m(\Omega)} & \le 2|t-s|( \|b\|_{\infty}+ \lambda\|X-\hat X^n\|_{L^m(\Omega; C^0([0,1]))}),%\sup_{r\in[s,t]}\|X_r-\hat X_r^n\|_{L^m(\Omega))}, 
        \label{eq:disc_stoc_cont_psi}
\end{align}
\begin{align} 
        \| h^n_{k_n(t)} -\mE_s h^n_{k_n(t)} \|_{L^m(\Omega)} & \le 2 |t-s|( \|b\|_{\infty}+ \lambda\|X-\hat X^n\|_{L^m(\Omega,C^0([0,1]))}). \label{eq:disc_stoc_cont_xi0}
    \end{align}   
Moreover, for any $t\geq\frac1n$ we have
    \begin{equation}\label{eq:xi_measurable0}
    	h^n_{k_n(t)}\in \mathcal{F}_{k_n(t)-\frac1n}.
    \end{equation}
\end{lemma}

\begin{proof}
    We first prove \eqref{est:C1-psi} and \eqref{est:C1-phi}. By definition of $\varphi$ and $\psi$ we have
    \begin{align*}
    [\varphi]_{L^m(\Omega,C^1[s,t])}=&[X-B^H]_{L^m(\Omega,C^1[s,t])}= \Big[\int_0^\cdot b(X_r)\d r\Big]_{L^m(\Omega,C^1[s,t])  }\leq \|b\|_\infty,\\
     [\psi^n]_{L^m(\Omega,C^1[s,t])}=&[\hat X^n-B^H]_{L^m(\Omega,C^1[s,t])}= \Big[\int_0^\cdot b(\hat X_{k_n(r)}^n)\d r+\lambda \int_0^\cdot X_r-\hat X_r^n\d r\Big]_{L^m(\Omega,C^1[s,t])  }\\&\leq\|b\|_\infty+\lambda\|X-\hat X^n\|_{L^m(\Omega; C^0([0,1]))}.
\end{align*}

We now prove \eqref{eq:stoc_cont_psi} and \eqref{eq:disc_stoc_cont_psi}. 
We will use the fact that for any $\mathcal{G}\subseteq\mathcal{F}$ sub-$\sigma$-algebra, $m\in[1,+\infty]$, if $Y,Z\in L^m(\Omega)$ and $Z$ is a $\mathcal{G}$-measurable random variable, then
\begin{equation}\label{eq:cond_comp}
    \|Y-\mE_{\mathcal{G}}Y\|_{L^m}\leq 2 \|Y-Z\|_{L^m(\Omega)}.
\end{equation}
Since $\psi^n$ is adapted, we can take \eqref{eq:cond_comp} with $Y=\psi^n_t$ and $Z=\psi^n_s$. Then
\begin{equation*}
    \| \psi^n_t-\mE_s \psi^n_t \|_{L^m(\Omega)}  \le 2 \|b\|_{\infty}|t-s|+ 2 \lambda |t-s| \sup_{r\in[s,t]}\|X_r-\hat X_r^n\|_{L^m(\Omega)}.
\end{equation*}
For the estimate \eqref{eq:disc_stoc_cont_psi}, we first notice that if $k_n(t)<s$ then
\begin{equation*}
    \psi^n_{k_n(t)} -\mE_s \psi^n_{k_n(t)} = \psi^n_{k_n(t)} - \psi^n_{k_n(t)} =0.
\end{equation*}
Then we can consider the case $k_n(t)\ge s$. Then, by \eqref{eq:cond_comp} with $Y=\psi^n_{k_n(t)}$ and $Z=\psi^n_s$,
\begin{equation*}
    \| \psi^n_{k_n(t)}-\mE_s \psi^n_{k_n(t)} \|_{L^m(\Omega)}  \le 2 \|b\|_{\infty}|k_n(t)-s|+ 2 \lambda |k_n(t)-s| \sup_{r\in[s,k_n(t)]}\|X_r-\hat X_r^n\|_{L^m(\Omega)}.
\end{equation*}
Then \eqref{eq:disc_stoc_cont_psi} follows from the fact that $k_n(t)-s\le t-s$ since $k_n(t)\ge s$.

From the same proof also follows \eqref{eq:disc_stoc_cont_xi0}.

Finally, notice that the property \eqref{eq:xi_measurable0} is clearly true by definition of $h$ \eqref{def:h}. 
\end{proof}

\iffalse
\begin{lemma}\label{lem:S2-Gir}
    For $t\in[0,1]$, let  $h^n_t$ be as \eqref{def:h}. Then for any $m\geq 2$, any $(s,t)\in[0,1]^2_\leq$, we have
    \begin{align*}   
    & \Bigl\|\exp\Big(\big|\int_s^t w_r (f(B_{r}+h^n_{r})-f(B_{k_n(r)}+h^n_{k_n(r)}))\d r\big|^2\Big)\Bigr\|_{L^m(\Omega)}\leq ....
    \end{align*}
\end{lemma}

\begin{proof}
  We see that \cref{lem:prelim_S21} and \eqref{lem:prelim_S22} verify all of the conditions from \cref{lem:S21} and \cref{lem:S22}. Hence  \eqref{est:S21} and \eqref{est:SSL-S22} imply \todo{in order to verify VMO/JN inequ we need to update our previous estimates in the conditional version!} 
  \begin{align*}
    &\Bigl\|\int_s^t w_r (f(B_{r}+h^n_{r})-f(B_{k_n(r)}+h^n_{k_n(r)}))\d r\Bigr\|_{L^m(\Omega)}\\ & \leq N\|w\|_\infty\|f\|_\infty\big(|t-s|^{1-H{\mu_1}} n^{-\mu_1}K^{\mu_1}    + n^{-\mu_2 H} |t-s|^{2-(\mu_2+1)H}K\big).
  \end{align*}
  Denote 
  \begin{align*}
      V_t:=\int_0^t w_r (f(B_{r}+h^n_{r})-f(B_{k_n(r)}+h^n_{k_n(r)}))\d r,
  \end{align*}
  clearly it is 
\end{proof}
      \fi

\begin{lemma}
    \label{lem:S2-inter}
    For $t\in[0,1]$, denote $\rho^n_t:=\lambda \int_0^t X_r-X_{k_n(r)}^n\d r$, 
    let  $h^n_t$ be as \eqref{def:h}.   Let $ \mu_1\in(0,\frac{1}{2H}),\mu_2\in(0,\frac{1-H}{H})$.  Then for any $(s,t)\in[0,1]^2_\leq$, we have
    \begin{align} \label{est:inter-S2}
    & \Big\|\int_s^t w_r (f(B_{r}+h^n_{r}+\rho^n_r)-f(B_{k_n(r)}+h^n_{k_n(r)}+\rho^n_{k_n(r)}))\d r\Big\|_{L^m(\Omega)}\nonumber\\&\leq N   \|w\|_\infty \|f\|_\infty M^\frac{1}{2}|t-s|^\frac{1}{2}\big( n^{-\mu_1H} |t-s|^{1-\mu_1H-\eps}+  n^{-\mu_2H}(t-s)^{2-(\mu_2+1)-\eps} \big)^\frac{1}{2}\nonumber\\&\qquad\qquad\qquad\qquad\qquad(1+\lambda\| X-\hat X^n\|_{L_m(\Omega,C^\eta([0,1]))})
    \end{align}
    where $N$ depends only on $\mu_1,\mu_2$.
\end{lemma}
\begin{proof}
First let $f\in C^1(\mR^d)$. Let $K$ be from \eqref{con:K} and
$$F:=\frac{\int_s^t w_r (f(\tilde B_{r}+h^n_{r})-f(\tilde B_{k_n(r)}+h^n_{k_n(r)}))\d r}{\|w\|_\infty \|f\|_\infty MK\big( n^{-\mu_1H} |t-s|^{1-\mu_1H-\eps}+  n^{-\mu_2H}(t-s)^{2-(\mu_2+1)H-\eps} \big)}.$$ We introduce a new probability measure $\mQ$ with $$\frac{\d\mP}{\d\mQ}=\exp\Big(-\int_0^1 \int_0^t\rho_r^n\d r\d W_t-\frac{1}{2}\int_0^1 (\int_0^t\rho_r^n\d r)^2\d t \Big).$$ Girsanov theorem implies that under $\mQ$ the process $\tilde B:=(B+\rho^n)$ is a fractional Brownian motion.

Let 
$$\Gamma:=\mE^\mQ\exp(|F|^2).$$ By \eqref{est:exp-S22} 
we know there exists a constant $N$ depending only on $\mu_1,\mu_2,d$ so that $ \Gamma<N$. 
Now we apply  \cref{c:Orlicz}, Girsanov theorem and \cref{p:fbm} then get
    \begin{align*}
      \mE^\mP|F|^m&\lesssim (1+\log \Gamma)^\frac{m}{2}(1+\mE^\mP(\log^\frac{m}{2}(1+\frac{\d \mP}{\d \mQ})))\\&\lesssim 1+  \E\|\rho^n\|_{W^{\frac12+H+\eps,2}([0,1])}^m\lesssim 1+\lambda^m\|\int_0^\cdot X_r-\hat X_{k_n(r)}^n\d r\|_{L_m(\Omega,W^{\frac12+H+\eps,2}([0,1]))}^m
      \\&\lesssim1+\lambda^m\| X-\hat X^n\|_{L_m(\Omega,C^\eta([0,1]))}^m.
    \end{align*}
    It yields
    \begin{align*}
       &\Big\|\int_s^t w_r (f(B_{r}+h^n_{r}+\rho^n_r)-f(B_{k_n(r)}+h^n_{k_n(r)}+\rho^n_{k_n(r)}))\d r\Big\|_{L^m(\Omega)}\\&\leq N   \|w\|_\infty \|f\|_\infty MK\big( n^{-\mu_1H} |t-s|^{1-\mu_1H-\eps}+  n^{-\mu_2H}(t-s)^{2-(\mu_2+1)H-\eps} \big)\\&\qquad\qquad\qquad\qquad\qquad(1+\lambda\| X-\hat X^n\|_{L_m(\Omega,C^\eta([0,1]))})
       \\&\leq N   \|w\|_\infty \|f\|_\infty M^\frac{1}{2}|t-s|^\frac{1}{2}\big( n^{-\mu_1H} |t-s|^{1-\mu_1H-\eps}+  n^{-\mu_2H}(t-s)^{2-(\mu_2+1)H-\eps} \big)^\frac{1}{2}\\&\qquad\qquad\qquad\qquad\qquad(1+\lambda\| X-\hat X^n\|_{L_m(\Omega,C^\eta([0,1]))}).
    \end{align*}
Now, for general $f$ being only bounded and measurable, \eqref{est:inter-S2} follows from Step 2 and Step  3 of the proof for \cref{lem:reg_new}. 
\end{proof}
%Denote $\tilde B:=B+\rho$. Following from [] we know that for a $\P$-fBM $B$, $\tilde B$ is also a fBM under $\d\Q:=\exp\big(-\int_0^1v_r^n\d W_r-\frac{1}{2}\int_0^1|v_r^n|^2\d r\big)\d\P$ where $W$ is a standard BM under $\P$ from \eqref{def:fBM-Hsmall1} and 
%\begin{align*}
%v_t:=\frac{\sin(\pi(H - 1/2))}{\pi k_H (H -1/2)}
%\Big(t^{1/2-H} u_t &+ (H-1/2)\int_0^t\frac{u_t-(t/s)^{H-1/2}u_s}{(t-s)^{H+1/2}}ds\Big), \\\quad u_t:&=\lambda X_t-\hat X_{k_n(t)}^n.
%\end{align*} Let $\mZ:=\frac{\d\P}{\d\Q}$. Now following from \cref{lem:Orlicz} we get  
 %    \begin{align*}    \E^\P& \Bigl|\int_s^t w_r (f(B_{r}+h^n_{r}+\rho^n_{r})-f(B_{k_n(r)}+h^n_{k_n(r)}+\rho^n_{k_n(r)}))\d r\Bigr|^m\\
 %= &\E^\Q\Bigl|\int_s^t w_r (f(B_{r}+h^n_{r}+\rho^n_{r})-f(B_{k_n(r)}+h^n_{k_n(r)}+\rho^n_{k_n(r)}))\d r\Bigr|^m \frac{\d\P}{\d\Q}\\
%\leq  &N \E^\Q\!\left[ Z\Bigl(1+(\log_+ Z)^{m/2}\Bigr) \right] \\&\times \left( 1+\log \E^Q \exp\bigl(
 %\Bigl|\int_s^t w_r (f(\wt B_{r}+h^n_{r})-f(\wt B_{k_n(r)}+h^n_{k_n(r)}))\d r\Bigr|^2\bigr) \right)^{m/2}%\\&\E^Q \mZ(1+(\log_+ \mZ)^{1/2})\times\\
 %\\&\times \log \E^Q \exp\bigl(
% \Bigl|\int_s^t w_r (f(\wt B_{r}+h^n_{r})-f(\wt B_{k_n(r)}+h^n_{k_n(r)}))\d r\Bigr|^2\bigr)
%\\=&:I_1\times I_2.
 %   \end{align*} 
  % We can see 
   % \begin{align*}
    %  I_1= \E^\Q\!\left[ Z\Bigl(1+(\log_+ Z)^{m/2}\Bigr) \right]= \E^\P\!\left[ \Bigl(1+(\log_+ Z)^{m/2}\Bigr) \right]\leq N(1+\lambda \|X-\hat X^n\|^m_{L^m(\Omega,C^\eta)}).
    %\end{align*}
    %For $I_2$,
    %we can apply John-Nurenberg inequality: 
%\end{proof}
\begin{proposition}\label{prop:S_est}
Let $m\geq2,\lambda>1.$ Let $ \mu_1\in(0,\frac{1}{2H}),\mu_2\in(0,\frac{1-H}{H}),%\mu_3\in[0,1],
\tau\in(0,1), \tilde\eta\in(0,1) $ so that $  \tilde\eta<1-\mu_1H.$
  % \begin{align*}
    %   \mu_3\tau+(1-\mu_3)> H,\qquad
%  
   %\end{align*}
      Then  there exists a constant $N=N(m,\mu_1,\mu_2,\mu_3,\tau,\tilde\eta,\|b\|_\infty)>0$ such that for any $(s,t)\in[0,1]_\leq^2$,  we have 
%Then for any $(s,t)\in[0,1]_\leq^2$, the following holds:
    \begin{align} 
        \label{est:S1}
        \big\|S_1^n(s,t)\big\|_{L^m(\Omega)}&\leq N |t-s|^{\tilde\eta}\big(\lambda^{-(1-\mu_1 H-\tilde\eta)}\|X-\hat X^n\|_{L^m(\Omega,C^0([s,t]))}^{\mu_1}\nonumber\\&\quad\qquad\qquad+\lambda^{-(2-(\mu_2+1)H-\tilde\eta)}\|X-\hat X^n\|_{L^m(\Omega,C^0([s,t]))}^{\mu_2} \nonumber\\&\quad\qquad\qquad+\lambda^{-(1+\tau-H-\tilde\eta)}\|X-\hat X^n\|_{L^m(\Omega,C^{\tau}([s,t]))}\big),
   \\
        \label{est:S21}
        \big\|S_{2}^n(s,t)\big\|_{L^m(\Omega)}\leq N &|t-s|^{\tilde\eta}(1+\lambda\| X-\hat X^n\|_{L_m(\Omega,C^\eta([0,1]))})\nonumber\\&\big(n^{-\frac{H\mu_1}{2}}\lambda^{-\frac{2-H\mu_1-\eps}{2}+\tilde\eta}+ n^{-\frac{\mu_2 H}{2}} \lambda^{-\frac{3-(1+\mu_2)H-\eps}{2}+\tilde\eta} \big).%\nonumber\\&\qquad\quad+n^{-\mu_1}\lambda^{-(1-\mu_1 H-{\tilde\eta})+\mu_1}\|X-\hat X^n\|_{L^m(\Omega,C^0([s,t]))}^{\mu_1}\nonumber\\&\qquad\quad+ n^{-\mu_2 H}\lambda^{-(2-(\mu_2+1)H-{\tilde\eta})+1}\|X-\hat X^n\|_{L^m(\Omega,C^0([s,t]))}\big),
    \end{align}
%\todo{to be double checked}
%   \begin{align}
 %       \label{est:S22}
  %      \big\|S_{22}^n(s,t)\big\|_{L^m(\Omega)}&\leq N  |t-s|^{\tilde\eta}\big(n^{-\mu_1 H}\lambda^{-(1- \mu_1 H-{\tilde\eta})}+n^{-\mu_2 H}\lambda^{-(2-(\mu_2+1)H-{\tilde\eta})}\nonumber\\&\qquad\qquad+n^{-\mu_2 H}\lambda^{-(2-(\mu_2+1)H-{\tilde\eta})+1}\|X-\hat X^n\|_{L^m(\Omega,C^0([s,t]))}\big).
 %   \end{align}

\end{proposition}
\begin{proof}
With \cref{lem:reg_new} %and \cref{lem:S21} and \cref{lem:S22} 
at hand, we can get \eqref{est:S1} via  taming \cref{lem:taming} and applying  \cref{lem:prelims}.
%Notice that \eqref{est:S21} and \eqref{est:S22} can be obtained in a similar way via \cref{lem:S21} and \cref{lem:S22} together with \cref{lem:taming}, meanwhile \cref{lem:prelim_S21} and \cref{lem:prelim_S22} verify the corresponding conditions, hence we only show \eqref{est:S1} with details.

For fixed $(s,t)\in[0,1]_\leq^2$ we denote  
\begin{align*}
    g(u):=\int^t_{t-u}e^{-\lambda(t-r)}\big(f(B_r^H+\varphi_r)-f(B_r^H+\psi_r)\big)\d r,
\end{align*}
now we can see that $S_{1}$ can be rewrote 
as $g(t-s)$.
%and
%\begin{align*}
 %   h(t):=\int_{0}^{t} e^{\lambda r}\big(f(B_r^H+\varphi_r)-f(B_r^H+\psi_r)\big)\d r,\quad g(t):=e^{-\lambda t} h(t)\quad t\in[0,1].
%\end{align*}
 %

For any $(l,h)\in[0,t-s]_\leq^2$, 
\begin{align*}
    g(h)-g(l)=\int^{t-l}_{t-h}w_r\big(f(B_r^H+\varphi_r)-f(B_r^H+\psi_r)\big)\d r
\end{align*}
where 
\begin{align*}
    w_r:=e^{-\lambda(t-r)}\text{ and } w_r\leq e^{-\lambda l}\text{ for }r\in[t-h,t-l].
\end{align*}
Apply \cref{lem:reg_new} on the interval $[t-h,t-l]$, we get
\begin{align*}
    \|g(h)-g(l)\|_{L^m(\Omega)}\leq N  &\|f\|_\infty e^{-\lambda l}\sum_{i=1}^3\Gamma_i|h-l|^{\tau_i}
\end{align*}
with taking
where 
\begin{align*}
   &  \Gamma_1=|t-s|^{1-H\mu_1}\|\varphi-\psi\|_{L^m(\Omega,C^0[s,t])}^{\mu_1},\qquad \tau_1=1-H\mu_1,\\
  &  \Gamma_2=|t-s|^{2 -(\mu_2+1) H}\|\varphi-\psi\|_{L^m(\Omega,C^0([s,t]))}^{\mu_2}[\varphi]_{L^m(\Omega,C^1[s,t])},\qquad\tau_2=2-(\mu_2+1)H,\\
  &   \Gamma_3=|t-s|^{1+\mu_3\tau + (1-\mu_3)-H}([\varphi]_{L^m(\Omega,C^1[s,t])}+[\psi]_{L^m(\Omega,C^1[s,t])})^{1-\mu_3}\|\varphi-\psi\|_{L^m(\Omega,C^\eta([s,t]))}^{\mu_3},\\&\qquad\text{ and }\qquad \tau_3=1+\mu_3\tau + (1-\mu_3)-H;
\end{align*}
by taking $\alpha=\tilde\eta$ (clearly $\tilde\eta\leq\min_i\tau_i$ here) we verify all of the conditions from \cref{lem:taming}, hence \eqref{est:S1} holds by taking $l=0$ and $h=t-s$ and applying \eqref{error:est}.

For getting \eqref{est:S21}, we set \begin{align*}
   \tilde g(u):=\int^t_{t-u}e^{-\lambda(t-r)}\big(f(B_r^H+\psi_r)-f(B_{k_n(r)}^H+\psi^n_{k_n(r)})\big)\d r,\quad (s,t)\in[0,1]_\leq^2.
\end{align*} 
For such $\tilde  g$, by \cref{lem:S2-inter} we have for any $(l,h)\in[0,t-s]_\leq^2$,
\begin{align*}
    \|\tilde g(h)-\tilde g(l)\|_{L^m(\Omega)}\leq N  &\|f\|_\infty e^{-\lambda l}\sum_{i=1}^2\tilde\Gamma_i|h-l|^{\tilde\tau_i} 
\end{align*}
where 
\begin{align*}
   &\tilde \Gamma_1=|t-s|^{1-\frac{H\mu_1-\eps}{2}}n^{-\frac{H\mu_1}{2}}(1+\lambda\| X-\hat X^n\|_{L_m(\Omega,C^\eta([0,1]))}),\qquad\tilde \tau_1=1-\frac{H\mu_1-\eps}{2},\\
  &  \tilde\Gamma_2=|t-s|^{\frac{3-(\mu_2+1) H-\eps}{2}}n^{-\frac{\mu_2H}{2}}(1+\lambda\| X-\hat X^n\|_{L_m(\Omega,C^\eta([0,1]))}),\qquad\tilde \tau_2=\frac{3-(\mu_2+1) H-\eps}{2},
  %\\
  %& \tilde \Gamma_3=|t-s|^{1+\mu_3\tau + (1-\mu_3)-H}([\varphi]_{L^m(\Omega,C^1[s,t])}+[\psi]_{L^m(\Omega,C^1[s,t])})^{1-\mu_3}\|\varphi-\psi\|_{L^m(\Omega,C^\eta([s,t]))}^{\mu_3},\\&\qquad\text{ and }\qquad\tau_3=1+\mu_3\tau + (1-\mu_3)-H;
\end{align*}
now we take $\tilde\alpha=\tilde\eta$ then get \eqref{est:S21} by \eqref{lem:taming}.
\end{proof}

We are now ready to  give 
\begin{proof}
    [{\bf Proof of \cref{thm:main} and \cref{thm:main-EM}}]\label{proof-main}
Concerning the existence of the weak solution of \eqref{eq:SDE}, it has been obtained in \cite[Theorem 8.2]{GaGe}.%..... %\todo{be careful, [Theorem 8.2, GG] shows weak existence assuming $b\in C^\eps$}\\

Let $X$ be one such weak solution, and let $X^n$ satisfy
\eqref{eq:SDE-EM}.  We are going to first show \eqref{est:rate}, which actually meanwhile shows the weak uniqueness. Indeed, if $\tilde X$ is also a weak solution to \eqref{eq:SDE},  then from  \eqref{est:rate} we also have 
\begin{align*}
     \mW(\L(\tilde X),\L(X^n))\leq      Cn^{-\frac{2H+1-4H^2}{4}}, %n^{-(\frac12-H+\frac{1}{4H})+\eps},
\end{align*}
hence 
\begin{align*}
    \mW(\L(\tilde X),\L(X))&\leq   \mW(\L(\tilde X),\L(X^n))+  \mW(\L( X^n),\L(X))\\&  \leq Nn^{-\frac{2H+1-4H^2}{4}}, % n^{-(\frac12-H+\frac{1}{4H})+\eps},
\end{align*}
which yields the weak uniqueness as $n\rightarrow\infty$.
\\

In the following we show  \eqref{est:rate}. Let $\hat X^n$ satisfy
\eqref{eq:EM-nt}.  Following from \eqref{ieq:EM-main}, there are mainly three key quantities we need to get: $\|X-\hat X^n\|_{C([0,1])}$ (in another words $\|X-\hat X^n\|_{C^0([0,1])}$), $\|X-\hat X^n\|_{C^\eta([0,1])}$ and finally $\mW(\L(\tilde X),\L(X))$, for which we give the proof in 3 steps.

\textbf{Step 1. $C^0$ norm estimate} 
From the estimates  \eqref{est:EM-X-Xn}, \eqref{est:S1} and \eqref{est:S21}, %and \eqref{est:S22} 
we get for any 
$ \mu_1\in(0,\frac{1}{2H}),\mu_2\in(0,\frac{1-H}{H}),%\mu_3\in[0,1],
\tau\in(0,1), 
\tilde\eta\in(0,1) $ so that 
$ %\mu_3\tau+(1-\mu_3)> H,
\tilde\eta<1-\mu_1H$, 
\begin{align}
    \big\| & ( X_t-\hat X_t^n)-( X_s-\hat X_s^n) \big\|_{L^m(\Omega)}\nonumber\\\leq&N|t-s|^{\tilde\eta}\lambda^{\tilde\eta}\Big(\lambda^{-(1-\mu_1 H)}\|X-\hat X^n\|_{L^m(\Omega,C^0([s,t]))}^{\mu_1}\nonumber\\&\qquad\qquad+\lambda^{-(2-(\mu_2+1)H)}\|X-\hat X^n\|_{L^m(\Omega,C^0([s,t]))}^{\mu_2} \nonumber\\&\qquad\qquad+\lambda^{-(1+\tau-H)}\|X-\hat X^n\|_{L^m(\Omega,C^{\tau}([s,t]))}\nonumber\\&\qquad\qquad+n^{-\frac{H\mu_1}{2}}\lambda^{-\frac{2-H\mu_1-\eps}{2}}(1+\lambda\| X-\hat X^n\|_{L_m(\Omega,C^\eta([0,1]))})\nonumber\\&\qquad\qquad+ n^{-\frac{\mu_2 H}{2} } \lambda^{-\frac{3-(1+\mu_2)H-\eps}{2}} (1+\lambda\| X-\hat X^n\|_{L_m(\Omega,C^\eta([0,1]))}).
    \label{est:increment}
\end{align}
Choosing $\mu_1\equiv\mu_2$ (for any $\mu_2<\frac{1-H}{H}<\frac{1}{2H}$) and $\tilde\eta\equiv\tau=1-\mu_2 H$ in \eqref{est:increment}, we get
\begin{align}
    \big\| X-\hat X^n \big\|_{L^m(\Omega,C^{\tau}([0,1]))}\leq&N\big(\|X-\hat X^n\|_{L^m(\Omega,C^0([s,t]))}^{\mu_2}\nonumber\\&+\lambda^{-(1-H)}\|X-\hat X^n\|_{L^m(\Omega,C^0([s,t]))}^{\mu_2} \nonumber\\&+\lambda^{-(1-H)}\|X-\hat X^n\|_{L^m(\Omega,C^{\tau}([s,t]))}\nonumber\\&+ n^{-\frac{\mu_2 H}{2}} \lambda^{-\frac{\mu_2H-\eps}{2}} \nonumber\\&+n^\frac{-H\mu_2}{2}\lambda^{\frac{2-\mu_2H+\eps}{2}}\|X-\hat X^n\|_{L^m(\Omega,C^\eta([0,1]))}\nonumber\\&+ n^\frac{-H\mu_2}{2}\lambda^{-\frac{1-H +\mu_2H-\eps}{2}}\nonumber\\&+ n^\frac{-H\mu_2}{2}\lambda^{\frac{1+H -\mu_2H +\eps}{2}}\|X-\hat X^n\|_{L^m(\Omega,C^\eta([0,1]))}\big)
\nonumber\\\leq &N\big(\|X-\hat X^n\|_{L^m(\Omega,C^0([s,t]))}^{\mu_2}\nonumber\\&+\lambda^{-(1-H)}\|X-\hat X^n\|_{L^m(\Omega,C^0([s,t]))}^{\mu_2} \nonumber\\&+\lambda^{-(1-H)}\|X-\hat X^n\|_{L^m(\Omega,C^{\tau}([s,t]))}\nonumber\\&+ n^{-\frac{\mu_2 H}{2}} \lambda^{-\frac{\mu_2H-\eps}{2}} \nonumber\\&+n^\frac{-H\mu_2}{2}\lambda^{\frac{2-\mu_2H+\eps}{2}}\|X-\hat X^n\|_{L^m(\Omega,C^\eta([0,1]))}\big).
\end{align}
Since $H<1$ then for any $\delta\in(0,1)$ we can choose $\lambda\gg1$ such that $\lambda^{-(1-H)}\|X-\hat X^n\|_{L^m(\Omega,C^{\tau}([s,t]))}<\delta\|X-\hat X^n\|_{L^m(\Omega,C^{\tau}([s,t]))}$.
Then for any $\mu_2\in\big(0,\frac{1-H}{H}\big)$ %and for $\tau=1-\mu_2 H$ we get
\begin{align}
    \lambda^{-(2-(\mu_2+1)H)}\big\| X-\hat X^n \big\|_{L^m(\Omega,C^{\tau}([0,1]))}\leq&N(\lambda^{-(2-(\mu_2+1)H)}\|X-\hat X^n\|_{L^m(\Omega,C^0([s,t]))}^{\mu_2}\nonumber\\&+\lambda^{-(1-H)}\lambda^{-(2-(\mu_2+1)H)}\|X-\hat X^n\|_{L^m(\Omega,C^0([s,t]))}^{\mu_2} \nonumber\\&+ n^\frac{-H\mu_2}{2}\lambda^{-\frac{3-(\mu_2+1)H-\eps}{2}} \lambda^{-\frac{1-H}{2}} \nonumber\\&+n^\frac{-H\mu_2}{2}\lambda^{-\frac{1-(\mu_2+1)H-\eps}{2}} \lambda^{-\frac{1-H}{2}}\|X-\hat X^n\|_{L^m(\Omega,C^\eta([0,1]))}).
    \label{est:CH}
\end{align}
We now %fix $\tau\equiv1-\mu_2 H$ 
plug \eqref{est:CH} in \eqref{est:increment} and we get
\begin{align}
\big\| & ( X_t-\hat X_t^n)-( X_s-\hat X_s^n) \big\|_{L^m(\Omega)}\nonumber\\\leq&N|t-s|^{\tilde\eta}\lambda^{\tilde\eta}\Big(\lambda^{-(1-\mu_1 H)}\|X-\hat X^n\|_{L^m(\Omega,C^0([s,t]))}^{\mu_1}\nonumber\\&\qquad\qquad+\lambda^{-(2-(\mu_2+1)H)}\|X-\hat X^n\|_{L^m(\Omega,C^0([s,t]))}^{\mu_2} \nonumber\\&\qquad\qquad+n^{-\frac{H\mu_1}{2}}\lambda^{-\frac{2-H\mu_1-\eps}{2}}(1+\lambda\| X-\hat X^n\|_{L_m(\Omega,C^\eta([0,1]))})\nonumber\\&\qquad\qquad+ n^{-\frac{\mu_2 H}{2} } \lambda^{-\frac{3-(1+\mu_2)H-\eps}{2}} (1+\lambda\| X-\hat X^n\|_{L_m(\Omega,C^\eta([0,1]))}).
    \label{est:increment00}
\end{align}
%{\color{red}(NB: the new terms from the $\tau$-norm are either equal or smaller compared to the rhs of \eqref{est:increment})} 
By Young inequality, for small $\delta\in(0,1)$,
\begin{align}
    &\big\|  ( X_t-\hat X_t^n)-( X_s-\hat X_s^n) \big\|_{L^m(\Omega)}\nonumber\\\leq&N|t-s|^{\tilde\eta}\lambda^{\tilde\eta}\Big(\lambda^{-\gamma_1}+\delta\|X-\hat X^n\|_{L^m(\Omega,C^0([s,t]))}\nonumber\\&\qquad\qquad+n^{-\frac{H\mu_1}{2}}\lambda^{-\frac{2-H\mu_1-\eps}{2}}\nonumber\\&\qquad\qquad+n^{-\frac{H\mu_1}{2}}\lambda^{-\frac{2-H\mu_1-\eps}{2}+1}\| X-\hat X^n\|_{L_m(\Omega,C^\eta([0,1]))}\nonumber\\&\nonumber\qquad\qquad+ n^{-\frac{\mu_2 H}{2} } \lambda^{-\frac{3-(1+\mu_2)H-\eps}{2}} \\&\qquad\qquad+ n^{-\frac{\mu_2 H}{2} } \lambda^{-\frac{3-(1+\mu_2)H-\eps}{2}+1} \| X-\hat X^n\|_{L_m(\Omega,C^\eta([0,1]))}
\Big),
    \label{est:increment2}
\end{align}
where
\begin{align*}
\gamma_1 := \min\Big(\frac{1-\mu_1H}{1-\mu_1},\frac{2-(\mu_2+1)H}{1-\mu_2}\Big).
\end{align*}
Choosing $\tilde\eta=0, s=0$ and taking the supremum on $t\in(0,1)$ and for small$\delta$ (so that we can absorb $\delta\|X-\hat X^n\|_{L^m(\Omega,C^0([s,t]))}$ in the left hand side), we get
\begin{align}
    \big\| X-\hat X^n \big\|_{L^m(\Omega,C^{0}([0,1]))}\leq&N(\lambda^{-\gamma_1}+n^{-\frac{H\mu_1}{2}}\lambda^{-\frac{2-H\mu_1-\eps}{2}}\nonumber\\&\qquad+n^{-\frac{H\mu_1}{2}}\lambda^{\frac{\mu_1H+\eps}{2}}\| X-\hat X^n\|_{L_m(\Omega,C^\eta([0,1]))}\nonumber\\&\nonumber\qquad+ n^{-\frac{\mu_2 H}{2} } \lambda^{-\frac{3-(1+\mu_2)H-\eps}{2}} \\&\qquad+ n^{-\frac{\mu_2 H}{2} } \lambda^{-\frac{1-(1+\mu_2)H-\eps}{2}} \| X-\hat X^n\|_{L_m(\Omega,C^\eta([0,1]))}).
\label{est:C0}
\end{align}

\textbf{Step 2. $C^\eta$ norm estimate}
Substituting \eqref{est:C0} in \eqref{est:increment00} and choosing $\tilde\eta=\eta\in(H-\frac12,\frac12]$  we get
\begin{align}
    \big\| X-\hat X^n \big\|_{L^m(\Omega,C^{\eta}([0,1]))}\leq&N\lambda^\eta\Big(\lambda^{-\gamma_1}+n^{-\frac{H\mu_1}{2}}\lambda^{-\frac{2-H\mu_1-\eps}{2}}\nonumber\\&\qquad+n^{-\frac{H\mu_1}{2}}\lambda^{\frac{\mu_1H+\eps}{2}}\| X-\hat X^n\|_{L_m(\Omega,C^\eta([0,1]))}\nonumber\\&\nonumber\qquad+ n^{-\frac{\mu_2 H}{2} } \lambda^{-\frac{3-(1+\mu_2)H-\eps}{2}} \\&\qquad+ n^{-\frac{\mu_2 H}{2} } \lambda^{-\frac{1-(1+\mu_2)H-\eps}{2}} \| X-\hat X^n\|_{L_m(\Omega,C^\eta([0,1]))}\Big)\nonumber\\\leq&N\Big(\lambda^{-\gamma_1+\eta}+n^{-\frac{H\mu_1}{2}}\lambda^{-\frac{2-H\mu_1-\eps}{2}+\eta}\nonumber\\&\qquad+n^{-\frac{H\mu_1}{2}}\lambda^{\frac{\mu_1H+\eps}{2}+\eta}\| X-\hat X^n\|_{L_m(\Omega,C^\eta([0,1]))}\nonumber\\&\nonumber\qquad+ n^{-\frac{\mu_2 H}{2} } \lambda^{-\frac{3-(1+\mu_2)H-\eps}{2}+\eta} \\&\qquad+ n^{-\frac{\mu_2 H}{2} } \lambda^{-\frac{1-(1+\mu_2)H-\eps}{2}+\eta} \| X-\hat X^n\|_{L_m(\Omega,C^\eta([0,1]))}\Big).
    \label{est:Ceta0}
\end{align}
We notice that we can get a bound for $\big\| X-\hat X^n \big\|_{L^m(\Omega,C^{\eta}([0,1]))}$ when the following conditions are satisfied
\begin{align*}
    n^{-\frac{H\mu_1}{2}}\lambda^{\frac{\mu_1H+\eps}{2}+\eta}<1,\quad 
    n^{-\frac{\mu_2 H}{2} } \lambda^{-\frac{1-(1+\mu_2)H-\eps}{2}+\eta} <1.
\end{align*}
We set $\lambda = N n^\alpha$, for large enough $N>0$, and the conditions become
\begin{align*}
    {-\frac{H\mu_1}{2}} +{\alpha\frac{\mu_1H+\eps}{2}+\alpha\eta}<0,\quad 
    {-\frac{\mu_2 H}{2} }{-\alpha\frac{1-(1+\mu_2)H-\eps}{2}+\alpha\eta} <0.
\end{align*}
which means (when $\mu_2\in(\frac{3-4H}{2H},\frac{1-H}{H})$ are large enough,
\begin{align}
     {\alpha}<&{\frac{H\mu_1}{\mu_1H+\eta+\eps}}=:\alpha_1,\label{cond:a1}\\
    {\alpha} <&{\frac{\mu_2 H}{-1+(1+\mu_2)H+\eta+\eps} }=:\alpha_2.\label{cond:a2}
\end{align}
Assuming conditions \eqref{cond:a1} and \eqref{cond:a2}, that is $\alpha<\min(\alpha_1,\alpha_2)$, we get
\begin{align}
    \big\| X-\hat X^n \big\|_{L^m(\Omega,C^{\eta}([0,1]))}\leq&N\Big(\lambda^{-\gamma_1+\eta}+n^{-\frac{H\mu_1}{2}}\lambda^{-\frac{2-H\mu_1-\eps}{2}+\eta}+ n^{-\frac{\mu_2 H}{2} } \lambda^{-\frac{3-(1+\mu_2)H-\eps}{2}+\eta} \Big)\nonumber\\\leq&N\Big(n^{\alpha(\eta-\gamma_1)}+n^{-\frac{H\mu_1}{2}+\alpha(\eta-\frac{2-H\mu_1-\eps}{2})}+ n^{-\frac{\mu_2 H}{2} +\alpha(\eta-\frac{3-(1+\mu_2)H-\eps}{2})}\Big).
    \label{est:Ceta}
\end{align}

\textbf{Step 3. Final rate estimate.}

By \eqref{ieq:EM-main}, \eqref{est:C0}, and \eqref{est:Ceta},
\begin{align*}
\mW(\L(X^n),\L(X))
\leq N\big(&n^{-\delta_0(\alpha)}+n^{-\delta_1(\alpha)}+n^{-\delta_2(\alpha)}\big),
\end{align*}
where
\begin{align*}
\delta_0(\alpha)=\alpha(\gamma_1-\eta-1),&\qquad
\delta_1(\alpha)=\frac{H\mu_1}{2}-\alpha(\eta+\frac{H\mu_1+\eps}{2}),
\\\delta_2(\alpha)&=\frac{H\mu_2}{2}-\alpha(\eta+\frac{(1+\mu_2)H-1+\eps}{2}).
\end{align*}
Recall that
$
\gamma_1=\min\left\{\frac{1-H\mu_1}{1-\mu_1},
\frac{2-(1+\mu_2)H}{1-\mu_2}\right\}.
$
We choose the parameters sufficiently close to
$$
\mu_1=\frac1{2H},\qquad
\mu_2=\frac{1-H}{H},\qquad
\eta=H-\frac12,\qquad \eps=0,
$$
with the strict admissibility conditions preserved. At these limiting
values,
$$
\gamma_1=\frac{H}{2H-1},\qquad
\gamma_1-\eta-1
=\frac{2H+1-4H^2}{2(2H-1)}>0,
$$
where the positivity follows from
$H<(1+\sqrt5)/4$.
Thus $\delta_0$ is increasing in $\alpha$, while
$\delta_1$ and $\delta_2$ are decreasing. The intersection points
$\delta_0(\alpha_3)=\delta_1(\alpha_3)$ and
$\delta_0(\alpha_4)=\delta_2(\alpha_4)$ are
\begin{align}
\alpha_3&=\frac{H\mu_1}{2\gamma_1-2+H\mu_1+\eps},\label{cond:a3}\\
\alpha_4&=\frac{H\mu_2}{2\gamma_1-3+(1+\mu_2)H+\eps}.\label{cond:a4}
\end{align}
Their limits are
$$
\alpha_3\longrightarrow\frac{2H-1}{3-2H},\qquad
\alpha_4\longrightarrow\frac{2H-1}{2}.
$$
Since $H>1/2$, the second limit is strictly smaller than the first.
Consequently, for parameters sufficiently close to their limiting
values, $\alpha_4<\alpha_3$, and the maximum of
$\min\{\delta_0(\alpha),\delta_1(\alpha),\delta_2(\alpha)\}$
is attained at $\alpha=\alpha_4$, provided the absorption
conditions from Step 2 hold.

Indeed, those conditions are
\begin{align*}
\alpha(H\mu_1+2\eta+\eps)&<H\mu_1,\\
\alpha((1+\mu_2)H-1+2\eta+\eps)&<H\mu_2.
\end{align*}
At the limiting values, with $\alpha=(2H-1)/2$, they reduce to
$$
\frac{2H-1}{2}<\frac1{4H-1},\qquad
\frac{2H-1}{2}<\frac{1-H}{2H-1}.
$$
Both inequalities are strict for
$1/2<H<(1+\sqrt5)/4$ (the second is equivalent to
$4H^2-2H-1<0$). By continuity, the absorption conditions
therefore remain valid for the above choice of parameters sufficiently
close to their limits.

It follows that the resulting rate is
$$
\min\{\delta_0(\alpha_4),\delta_1(\alpha_4),
\delta_2(\alpha_4)\}
=\alpha_4(\gamma_1-\eta-1)
\longrightarrow
\frac{2H+1-4H^2}{4}.
$$
Hence, for every sufficiently small $\tilde\eps>0$, choosing the
parameters sufficiently close to their limiting values gives
$$
\mW(\L(X^n),\L(X))
\leq N_{\tilde\eps}
 n^{-\frac{2H+1-4H^2}{4}+\tilde\eps}.
$$

\end{proof}
\begin{remark}\label{rem:H34}
Let us continue the discussion in  \cref{rem:about-S11}. 
Recall \cref{prop:S_est}, if we estimate the term $\|S_{1}^n(s,t)\|_{L^m(\Omega)}$ using \eqref{lem:reg-2_old} and \eqref{est:C1-psi} we get, for $\lambda>1$, 
   \begin{align} 
        \label{est:S1_old}
        \big\|S_1^n(s,t)\big\|_{L^m(\Omega)}&\leq N|t-s|^{\tilde\eta}\big(\lambda^{-(1-\mu_1 H-\tilde\eta)}\|X-\hat X^n\|_{L^m(\Omega,C^0([s,t]))}^{\mu_1}\nonumber%\\&\quad\qquad\quad+\lambda^{-(1+\mu_2(1-H)-\tilde\eta)}(1+\lambda\|X-\hat X^n\|_{L^m(\Omega,C^0([s,t]))})^{\mu_2} \big).
        \\&\quad\qquad\quad+\lambda^{-(1+\mu_2(1-H)-\tilde\eta)+\mu_2}\|X-\hat X^n\|_{L^m(\Omega,C^0([s,t]))}^{\mu_2}        \nonumber\\&\quad\qquad\quad+\lambda^{-(1+\mu_2(1-H)-\tilde\eta)}\big).
    \end{align}
    Then, proceeding from \eqref{est:EM-X-Xn} as in  the proof of \cref{thm:main} and \cref{thm:main-EM}, it is easy to find that the bound for  $\big\| X-\hat X^n \big\|_{L^m(\Omega,C^{\eta}([0,1]))}$ cannot be better than $\lambda^{-(1+\mu_2(1-H)-\eta)}$. Then, plugging in \eqref{ieq:EM-main}, we get that $\mW(\L(X^n),\L(X))$ is at best bounded by $\lambda^{-(1+\mu_2(1-H)-\eta-1)}$, where $\eta>H-\frac12$. Since $\lambda\approx n^\alpha$ (for some $\alpha>0$) is large, we need $1+\mu_2(1-H)-\eta-1>0$: this is possible only when $H<\frac34$. 
    Moreover, a similar analysis to the one in Step 3 of the proof of \cref{thm:main-EM}, shows that the convergence rate when we use \eqref{est:S1_old} is approximately
    \begin{equation*}
        \frac{3-4H}{2(3-2H)}=\frac12-\frac{H}{3-2H},
    \end{equation*}    
    % \begin{equation*}
    %     n^{-\frac{3-4H}{2(3-2H)}+\eps}%=n^{\frac12-\frac{H}{3-2H}-\eps}
    %     >n^{\frac{1+2H-H^2}{2}-\eps}.
    % \end{equation*}
    which is worse than $\frac{1+2H-H^2}{2}$ for $H\in(0,1)$.
    %Roughly, we get $\gamma_1=1+\mu_2(1-H)\approx 2-H$ and $\eps_0=\mu_2(1-H)-\eta\approx\frac32-2H$ (the approximations are for $\mu_2\approx1,\eta\approx H-\frac12$. If $\alpha=\alpha_5=\frac{\mu_1 H}{\mu_1 H -1 +\gamma_1}\approx\frac{1}{3-2H}$ and $\alpha\eps_0\approx\frac{3-4H}{2(3-2H)}$.
    
   In order to push the threshold above $H=\frac34$ and get a better rate, it is crucial that the terms on the right-hand side of \eqref{lem:reg-2e_new} have a factor $\|X-\hat X^n\|_{L^m(\Omega,C^0([s,t]))}$ or $\|X-\hat X^n\|_{L^m(\Omega,C^{\tau}([s,t]))}$. 
   
\end{remark}

\appendix
\section{Auxiliary lemma}

\begin{lemma}
    \label{lemm:indicators} Let $p\geq2$, $(S,T)\in[0,1]^2_\leq$. %$0\leq S\leq T\leq 1$. 
    Let $w:[0,1]\to \mR_+$ be a bounded continuous function. Let $\varphi:[0,1]\times\Omega\to\mR^d$ be measurable processes adapted to the filtration $(\cF_t)_{t\in[0,1]}$. Let $U\subset\R^d$ an open set of Lebesgue measure $\delta$. 
    Then there exist constants $N=N(m,\eps)>0$ such that for any $(s,t)\in[0,1]^2_\leq$ we have
    \begin{equation*}
        \Big\|\int_s^t w_r\mathbbm{1}_U(B^H_r+\varphi_r)dr\Big\|_{L^m(\Omega)}\leq N (1+[\varphi]_{L^m(\Omega,C^1([s,t]))}) \|w\|_\infty \delta^{\frac{d}{\eps}}.
    \end{equation*}
\end{lemma}
\begin{proof}
    We follow \cite[Proof of Lemma 4.6.]{BLM}. 
    By Urysohn’s lemma, there exists a sequence of bounded continuous functions $(f_n)_{n\geq0}$ such that $0\leq f_n\leq\mathbbm{1}_U$ for any $n\geq0$ and $f_n(x)\xrightarrow[n\to\infty]{}\mathbbm{1}_U(x)$ for any $x\in\R^d$. Then \begin{equation*}
        \lim_{n\to\infty} f_n(B^H_r+\varphi_r) = \mathbbm{1}_U(B^H_r+\varphi_r).
    \end{equation*}
    By \cite[Lemma 3.6]{BM} we have, for any $\eps\in(0,\frac12)$,
       \begin{equation*}
        \Big\|\int_s^t w_rf_n(B^H_r+\varphi_r)dr\Big\|_{L^m(\Omega)}\leq N \|w\|_\infty (1+[\varphi]_{L^m(\Omega,C^1([s,t]))})\|\mathbbm{1}_U\|_{L^{\frac{d}{\eps}}(\R^d)}.
        %\|f\|_{C^{-\eps}}
    \end{equation*}
   Then the thesis follows.% from the continuous embedding $L^{\frac{d}{\eps}}(\R^d) \subset C^{-\eps}(\R^d)$.
   
\end{proof}

\bibliographystyle{alpha}
\bibliography{references}

{\color{red}
}
\end{document}